\documentclass[12pt,reqno]{amsart}

\numberwithin{equation}{section}

\usepackage{amsmath,amsthm,amsfonts,amssymb,amscd,amstext}

\usepackage[pdftex,backref=page]{hyperref}
\usepackage{graphicx,a4wide}
\usepackage{euscript,xcolor}
\usepackage[shortlabels]{enumitem}

\newcommand{\qand}{\quad\text{and}\quad}

\theoremstyle{plain}
\newtheorem{maintheorem}{Theorem}
\newtheorem{maincorollary}[maintheorem]{Corollary}

\newtheorem{theorem}{Theorem}[section]
\newtheorem{proposition}[theorem]{Proposition}
\newtheorem{corollary}[theorem]{Corollary}
\newtheorem{lemma}[theorem]{Lemma}

\theoremstyle{definition}
\newtheorem{remark}[theorem]{Remark}

\newcommand{\hyp}{\textrm{Hyp}}
\newcommand{\htop}{\textrm{h}_{\textrm{top}}}
\newcommand{\diag}{\textrm{diag}}

\def \epsilon {\varepsilon}
\def \vrho {\varrho}

\def \wt {\widetilde}

\def \ov{\overline }

\newcommand{\cH}{\EuScript{H}}

\newcommand{\cL}{\EuScript{L}}

\newcommand{\U}{\EuScript{U}}

\newcommand \cD {{\mathcal D}}

\newcommand \cR {{\mathcal R}}
\newcommand \CS {{\mathcal S}}
\newcommand \cU {{\mathcal U}}

\newcommand \vfi {\varphi}

\newcommand{\RR}{{\mathbb R}}

\newcommand{\ZZ}{{\mathbb Z}}

\newcommand{\graph}{\operatorname{graph}}

\newcommand{\leb}{\operatorname{Leb}}

\newcommand{\supp}{\operatorname{supp}}

\newcommand{\diff}{\operatorname{Diff}}

\newcommand{\esup}{\operatorname{ess\,sup}}

\author{V. Araujo and V. Pinheiro}

\address{V. Araujo, Departamento de Matem\'atica, 
Universidade Federal da Bahia\\  
Av. Ademar de Barros s/n, 40170-110 Salvador, Brazil.}

\email{vitor.d.araujo@ufba.br or vitor.araujo.im.ufba@gmail.com}

\address{V. Pinheiro, Departamento de Matem\'atica,
  Universidade Federal da Bahia, Av. Ademar de Barros s/n,
  40170-110 Salvador, Brazil.}

\email{viltonj@ufba.br}


\date{\today}

\thanks{Work carried out at the Mathematics and Statistics Institute
  of the Federal University of Bahia. V.A. was partially supported by
  CNPq-Brazil (grant 304047/2023-6).  V.P. was partially supported by
  IMPA and PRONEX - Dynamical Systems.  Both V.A. and V.P. are
  partially  by Projeto Universal CNPq 401737/2025-0.}

\title[Long (un)stable manifolds with positive mass]{Long (un)stable
  manifolds with positive mass for hyperbolic measures admitting a
  continuous invariant splitting for $C^1$ diffeomorphisms}

\begin{document}

\begin{abstract}
  Given a $C^1$ diffeomorphism of a compact manifold with a
  non-atomic ergodic hyperbolic invariant probability measure $\mu$,
  whose Lyapunov exponents are larger than $\chi>0$ in modulus, and
  whose hyperbolic splitting continuously extends to a neighborhood of
  $\supp\mu$, there are $\theta,\rho>0$ and an iterate $N\ge1$ such
  that $f^N$ is non-uniformly hyperbolic with respect to $\mu$, and
  there is a compact subset $\cH$ where stable and unstable manifolds
  have size larger than $\varrho$ and whose mass $\mu(\cH)>\theta$ is
  bounded below away from zero.

  Moreover, $\theta$ explicitly depends only on the parameters $\chi$
  and the bounds of $Df$, while $\varrho$ also depends on the
  parameter $N$. This provides a quantitative version of Pesin's
  Stable and Unstable Manifold Theorem for $C^1$ smooth
  diffeomorphisms.

  Some corollaries in this setting are: ergodic measures with large
  entropy, admitting a continuous extension of the hyperbolic
  splitting to a neighborhood of their support, have long unstable
  manifolds for $C^1$ surface diffeomorphisms; and a weak version of
  the Strong Recurrence Property (SPR).
\end{abstract}

\maketitle
\tableofcontents


\section{Introduction}
\label{sec:introduction}

Nonuniform Hyperbolic Theory~\cite{Pe76,Pe77} (``Pesin's Theory'') is
one of the cornerstones of Differentiable Ergodic Theory with
fundamental consequences for the understanding of smooth (at least
H\"older-$C^1$) Dynamical Systems in the broadest sense; see
e.g.~\cite{katok80} and, for a more recent
exposition,~\cite{BarPes2007} or the survey~\cite{LIMA_2020surv}. The
search for extensions of this foundational result is
natural. Recently, the existence of (un)stable manifolds for
hyperbolic measures of a $C^1$ diffeomorphism was proved by Abdenur et
al. in~\cite{Abdenur2011} assuming that the hyperbolic splitting on
the support of the measure is dominated; and precise estimates on
properties and sizes of (un)stable manifolds by
Sarig~\cite{Sarig2013}, Lima and Matheus~\cite{LimaMatheus2018},
Ovadia~\cite{Ovadia18}, and Buzzi et al.~\cite{BuCroLi25} enabled the
construction of countable Markov partitions for H\"older-$C^1$
diffeomorphisms, surface diffeomorphisms with singularities and
three-dimensional flows without equilibria, for all hyperbolic
measures with ``large'' exponents.

The main result of this paper, improving on recent results from Cao et
al~\cite{CMY2017,caomizou,caomizou2025a} and also from the
authors'~\cite[Theorem F]{AraPi25}, provides a robust and quantitative
version of the stable and unstable manifold theorems for non-atomic
hyperbolic invariant measures $\mu$ for $C^1$ diffeomorphisms whose
hyperbolic Oseledets splitting admits a continuous extension to a
neighborhood of $\supp\mu$, instead of stronger assumptions of
H\"older-$C^1$ dynamics and/or dominated splitting.

Unlike the classical Pesin theory (see e.g.~\cite{LIMA_2020surv}), the
uniform size \(\rho\) of the manifolds and the mass \(\theta\) of
the \emph{coherent} hyperbolic block $\cH$, depend only on the
diffeomorphism \(f\) and the measure \(\mu\) through explicit
parameters \(N(f,\mu)\) of average hyperbolicity and \(\chi(\mu)\) of
minimum rate of expansion/contraction. This enables applications in
ergodic theory that require uniform control over sets of positive
measure.

This is done without losing any of the features provided by the
classical Pesin theory, namely the subexponential bounds on sizes of
invariant manifolds and comparison between the adapted Lyapunov norms
and the Riemannian norm of the manifold.  This
approach provides a \emph{continuous \(C^1\) lamination} on the block
\(\cH\), with uniform size of the manifolds and explicit
control of the hyperbolicity constants. 

This improvement on the invariant manifold theory for hyperbolic
measures is naturally connected to the notion of strong positive
recurrence (SPR) introduced by Buzzi et al. in~\cite{buzcrosar25}. In
Corollary~\ref{mcor:PRec} we establish a weak version of positive
recurrence for $C^1$ diffeomorphisms in our setting: for any
\(\chi>0\) and \(N\in\ZZ^+\), the mass of the hyperbolic block \(\cH\)
is uniformly bounded below away from zero for all non-atomic
hyperbolic invariant measures $\mu$ whose Lyapunov exponents are
larger that $\chi$ in modulus and such that $f^N$ is non-uniform
hyperbolic with respect to $\mu$.

For surface diffeomorphisms, every invariant probability measure of
positive entropy is hyperbolic and the parameter $N$ can always be
taken equal to $1$. Taking advantage of this, in
Corollary~\ref{mcor:hWus}, we relate the entropy of ergodic measures
with the size of (un)stable manifolds for $C^1$ surface
diffeomorphisms, improving the results of~\cite{LuoYang24}
and~\cite{ghezal25} to only $C^1$ smoothness, and showing, obtaining
the SPR property for compact invariant subsets of any surface
diffeomorphism, under the assumption of existence of continuous
$Df$-invariant splitting on a neighborhood of the invariant subset.

We provide natural examples of dynamical systems in our setting with
global (dominated) continuous invariant splitting of the tangent space
to the ambient manifold.

Our results also connect naturally with the global scenario
conjectured by Palis~\cite{Palis_2005, Palis_2008} for the behavior of
dynamical systems. Palis proposed that typical dynamical systems
exhibit only finitely many stochastically stable attractors whose
basins cover almost the entire phase space and support physical (SRB)
measures. The existence of hyperbolic coherent blocks with uniform
size of invariant manifolds and positive mass, bounded away from zero
independently of the fine details of $\mu$, provides a fundamental
measure-theoretic and geometric mechanism to handle non-uniformly
hyperbolic behavior. In particular, this weak positive recurrence
property serves as a building block for proving finiteness of SRB
measures or, more generally, measured homoclinic classes, and
understanding the dynamic stability in generic $C^1$ systems with
dominated or continuous splittings.

\section{Statement of results}
\label{sec:statement-results}

Let $M$ be a compact finite dimensional Riemannian manifold with an
induced distance $d$ and volume form $\leb$. If $M$ has a boundary,
then we assume that all the maps $f:M\to M$ to be considered send the
boundary in the interior $f(\partial M)\subset M\setminus\partial M$,
in what follows.

\subsection{Hyperbolic invariant probability measures}
\label{sec:invariant-sets-with}

Hyperbolicity of an invariant probability measure $\mu$ means
\emph{non-uniform hyperbolicity}. More precisely, we recall that
$\chi^+(x,v):=\limsup_{n\nearrow\infty}\log\|Df^n(x)v\|^{1/n}$
is the
forward Lyapunov exponent of $v\in T_x M\setminus\{\vec0\}$ as

The function $\chi(x,\cdot)$ admits at most $d$ distinct values
$\chi^+_1(x)>...>\chi^+_{p(x)}(x)$ on $T_x M\setminus\{0\}$ for
$\mu$-a.e. $x$, which is the \emph{Lyapunov Spectrum} of $\mu$. This
generates a filtration
$ 0\subsetneq V_{p(x)}(x) \subsetneq \cdots \subsetneq V_{1}(x)=T_xM$,
where $V_i(x):=\{v\in T_xM,\chi^+(x,v)\leq \chi^+_i(x)\}$ and the
functions $p(x), \chi^+_i(x)$ are Borel measurable and $f$-invariant;
the subspaces $V_i(x)$, $i=1,...,p(x)$ are $Df$-invariant and depend
Borel measurably on $x$.

We say that an $f$-invariant ergodic probability measure $\mu$ is
\emph{hyperbolic} if, for a full $\mu$-measure and $f$-invariant
subset $Y$, the tangent bundle over each $y\in Y$ splits into a sum
$T_y M=E^s_y\oplus E^u_y$ of invariant subspaces depending measurably
on $y$; where $E^s_y$ gives the direction with negative Lyapunov
exponents; and $E^u_y$ provides the direction with positive Lyapunov
exponents, i.e.
\begin{align}
  \label{eq:expsu}
  \lim_{n\to+\infty}\log\big\|Df^n\mid E^s_y\big\|^{1/n}
  =:\lambda_s
  <0
  <
 \lambda_u:= \lim_{n\to+\infty}\log\big\|(Df^n\mid E^u_y)^{-1}\big\|^{-1/n}  
\end{align}
This means that the Lyapunov Spectrum satisfies
$\lambda_s=\chi^+_{d_{u}+1}(y)<0 <\chi^+_{d_{u}}(y)=\lambda_u$, with
$d_u:=\dim E^u_Y$ a constant  by invariance and ergodicity, as well as
$d_s:=\dim E^s_Y$.

For any hyperbolic ergodic $f$-invariant measure $\mu$, we define
$\chi(\mu):= \min\{\lambda_u,-\lambda_s\}$ as an indication of the
``strength of hyperbolicity'' of $\mu$.

\subsection{Long invariant manifolds for hyperbolic measures with
  positive mass}
\label{sec:conseq-hyperb-domina}

To state our main result, we will say that an embedded disk
$\Delta\subset M$ is a (local) \emph{unstable manifold}, if
$d(f^{-n}(x),f^{-n}(y))\to0$ exponentially fast as $n\to+\infty$,
for $x,y\in\Delta$. Analogously, $\Delta$ is a (local) \emph{stable
  manifold}, if $d(f^n(x),f^n(y))\to0$ exponentially fast when
$n\to+\infty$, for $x,y\in\Delta$. We say that $\Delta$ has
\emph{inner radius larger} than $\delta>0$ around $x$, if there exists
a closed $\delta$-neighborhood $T^\delta_x$ of the origin in
$T_x\Delta$ and an immersion $\iota:T^\delta_x\to\Delta$ so that the
intrinsic distance between $\iota(0)$ and $\iota(p)$ within $\Delta$,
for any $p$ in the boundary $\partial T^\delta_x$, is at least
$\delta$.

For any function $\vfi:M\to\RR$ and map $g:M\circlearrowleft$ we write
$S^g_n\vfi$ for the ergodic sum $\sum_{i=0}^{n-1}\vfi\circ g^i$ with
$n>0$, and
$S_{-n}^g\vfi:=S_n^{g^{-1}}\vfi=\sum_{i=-n+1}^0\vfi\circ g^i$.  We
define $\phi_k^u (x):=\log\|(Df^k\mid E^u_x)^{-1}\|$ and
$\phi_k^s(x):=\log\| Df^k\mid E^s_x \|$ for each $k\ge1$ in what
follows and write $\phi^*=\phi_1^*$ for $*=s,u$.

The main result provides, for any ergodic hyperbolic $f$-invariant
probability measure $\mu$, a \emph{hyperbolic coherent block with
  positive $\mu$-measure and strong uniformly hyperbolic features}:
the mass of the block, the size of the (un)stable manifolds through
its points, and the corresponding constants affecting the rates of
expansion/contraction, as well as the angle between the stable and
unstable directions, depend only on $f$ and $\mu$ through $\chi(\mu)$
and a regularity parameter $N$. This parameter is an integer
$N=N(f,\mu)$, which is the smallest iterate so that, for
$\mu$-a.e. $x$ we have for all large enough $k\ge k(x)$
\begin{align}
  \label{eq:Nparameter}
  \frac1N \max\left\{  S_k\phi^s_N(x); S_k\phi^u_N(x)
  \right\}
  \le
  -k \frac{\chi(\mu)}2.
\end{align}
This parameter $N=N(f,\mu)$ is a quantitative estimate of
\emph{average hyperbolicity} of $\mu$ and Kingman's Subadditive
Ergodic Theorem ensures that it is always finite; see
Section~\ref{sec:hyperb-dominat-measu}.

\begin{maintheorem}[existence of hyperbolic coherent block with long
  (un)stable manifolds with positive frequency]
  \label{mthm:PesinC1}
  Let $f:M\circlearrowleft$ be a $C^1$ diffeomorphism, admitting an
  ergodic non-atomic $f$-invariant probability measure $\mu$, which is
  hyperbolic\footnote{In particular, $\mu$ has positive and negative
    Lyapunov exponents; see e.g.~\cite{Ara2020} and references
    therein.}  and whose hyperbolic Oseledets splitting admits a
  continuous extension $TU=E^{cs}\oplus E^{cu}$ to a neighborhood $U$
  of $\supp\mu$. Then there exist
  \begin{itemize}
  \item a constant $\theta=\theta(f,\chi(\mu))>0$ depending only on
    $f$ and $\mu$ through $\chi(\mu)$;
  \item constants $0<\lambda<1<\sigma$ and
    $C_1,C_2, \eta_0,\vrho_1>0$, depending only on $f$ and $\mu$
    through $\chi(\mu)$ and $N=N(f,\mu)$;
  \end{itemize}
  and a compact subset $\cH$ with $\mu(\cH)>\theta$, together with a
  full $\mu$-measure $f$-invariant subset $Y$, a small enough
  $\epsilon>0$ and positive Borel functions $\delta:Y\to(0,1]$ and
  $\eta:Y\to\RR^+$ such that
  \begin{enumerate}
  \item $e^{-\epsilon}\le \frac{\delta(fx)}{\delta(x)} \le e^\epsilon$
    and $e^{-\epsilon}\le \frac{\eta(fx)}{\eta(x)} \le e^\epsilon$ for
    all $x\in Y$;
  \item each $x\in Y$ admits a stable manifold $W^s_x(\delta(x))$ and
    an unstable manifold $W^u_x(\delta(x))$, both with inner radius at
    least $\delta(x)$, satisfying
    \begin{enumerate}
    \item $T_yW^s_x(\delta(x))=E^{cs}_y$ for $y\in W^s_x(\delta(x))$
      and $T_yW^u_x(\delta(x))=E^u_y$ for $y\in W^u_x(\delta(x))$;
    \item 
      $d(f^iy,f^iz) \le C_1\eta(x)\cdot\lambda^id(y,z)$, for all
     $y,z\in W^s_x(\delta(x))$ and  $i\in\ZZ^+$;
    \item 
      $d(f^iy,f^iz) \le C_2\eta(x)\cdot\sigma^i d(y,z)$ for all
      $y,z\in W^u_x(\delta(x))$ and  $i\in\ZZ^-$;
    \end{enumerate}
  \item the maps $x\in Y\mapsto W^*_x(\delta(x))$ form a measurable
    collection of $C^1$ disk embeddings into $M$, for
    $*\in\{s,u\}$.
  \item for $x\in\cH$ we have both $\delta(x)\ge\vrho_1$ and
  $\eta(x)\le\eta_0$, and $x\in\cH\mapsto W^*_x(\vrho_1)$ is
  continuous in the $C^1$ topology, $*\in\{s,u\}$ (i.e., the families of
  embeddings restricted to $\cH$ form a $C^1$ lamination).
\end{enumerate}
\end{maintheorem}

\subsection{Positive recurrence for $C^{1}$ diffeomorphisms}
\label{sec:positive-recurr-c1}

Motivated by the notion of Strong Positive Recurrence (SPR) from Buzzi
et al.~\cite{buzcrosar25}, we consider a class of hyperbolic blocks in
line with the statement and proof of Theorem~\ref{mthm:PesinC1}, as
follows.

Let us take $f\in\diff^{1}(M)$ admitting a compact invariant subset
$\Lambda$ with a continuous invariant splitting $E^{cs}\oplus E^{cu}$
defined in an open neighborhood $U$ of $\Lambda$.  For given constants
$\chi_0,\vrho_1>0$, let $\cH=\cH(f,\chi_0,\vrho_1)$ be the
\emph{compact subset} of $\Lambda$ so that the (continuous) splitting
$T_xM=E^s_x\oplus E^u_x$ for $x\in\cH$ satisfies
\begin{enumerate}[(A)]
\item for some constants $C,\epsilon>0$ and for all $m\ge0$, $n\in\ZZ$
  and $x\in\cH$
  \begin{align}\label{eq:Pesinblock}
    \|Df^m \mid E^{cs}_{f^nx}\|
    &\le
      Ce^{-\chi_0 m+\epsilon|n|} \qand
    \big\|Df^{-m} \mid E^{cu}_{f^nx}\big\|
    \le Ce^{-\chi_0 m+\epsilon|n|};
  \end{align}  
\item each $x\in \cH$ admits a stable manifold $W^s_x(\vrho_1)$ and an
  unstable manifold $W^u_x(\vrho_1)$, both with inner radius at least
  $\vrho_1$, satisfying items (2)-(3) of Theorem~\ref{mthm:PesinC1}
  with $C_1=C=C_2$ and $\eta(x)=1$
\end{enumerate}

\begin{remark}[comparison with the Pesin's hyperbolic block]
  \label{rmk:wPR}
  This definition assumes the existence of a continuous splitting and
  includes the uniform size of (un)stable manifolds through the
  coherent hyperbolic block of item (4) of Theorem~\ref{mthm:PesinC1}.
\end{remark}

Given the constant $\chi_0>0$ and integer $N_0\in\ZZ^+$, we write
$\hyp(f,\chi_0,N_0)$ for the collection of all
$(\chi_0,N_0)$-measures, that is, \emph{non-atomic} $f$-invariant
ergodic and \emph{hyperbolic} probability measures $\mu$ such that
\begin{enumerate}[(i)]
\item the hyperbolic Oseledets' splitting $E^s_x\oplus E^u_x$
  coincides with $E^{cs}_x\oplus E^{cu}_x$ for $\mu$-a.e. $x$.
\item $\chi(\mu)\ge\chi_0$ and~\eqref{eq:Nparameter} holds
  $\mu$-a.e. for some positive integer $N\le N_0$.
\end{enumerate}
This set is never empty for surface diffeomorphisms, as a consequence
of the works of Katok~\cite{katok80} and
Dolgopyat-Pesin~\cite{DolgPes_2002}; see also
Proposition~\ref{pr:NUEfrompos}.

\begin{maincorollary}[weak positive recurrence]
\label{mcor:PRec}
Let $f\in\diff^1(M)$ be a $C^1$ diffeomorphism with a compact
invariant subset $\Lambda$ with a continuous invariant splitting
$E^{cs}\oplus E^{cu}$ defined in an open neighborhood $U$ of
$\Lambda$.

We assume that $f\mid_\Lambda$ has positive topological entropy and
fix $0<\chi_0<\htop(f\mid_\Lambda)$ and $N_0\in\ZZ^+$.  Then there
exists $\theta_0=\theta(f,\chi_0)$ and $\vrho_0=\vrho_0(f,\chi_0)>0$ so
that we have $\mu(\cH(f,\chi_0,\vrho_0))>\theta_0$ for each
$\mu\in \hyp(f,\chi_0,N_0)$.
\end{maincorollary}

\subsection{The case of surface diffeomorphisms}
\label{sec:partic-case-surface}

Similarly to the recent results from~\cite{LuoYang24} for $C^\infty$
surface diffeomorphisms and invariant hyperbolic probability measures,
and also~\cite{ghezal25} for $C^2$ surface diffeomorphisms, we obtain
the following. 

\begin{maincorollary}[Entropy and robust long (un)stable manifolds]
  \label{mcor:hWus}
  Let $f\in\diff^1(M^2)$ be a $C^1$ surface diffeomorphism with a
  compact invariant subset $\Lambda$ with a continuous invariant
  splitting $E^{cs}\oplus E^{cu}$ defined in an open neighborhood $U$
  of $\Lambda$.

  We assume that $f\mid_\Lambda$ has positive topological entropy and
  write $\cL(\vrho)$ for the subset of points admitting stable and
  unstable manifolds with inner radius larger than $\vrho>0$.
 
  Then, for any $0<h<\htop(f\mid_\Lambda)$, there are constants
  $\vrho>0$ and $\theta>0$ so that $\mu(\cL(\vrho))> \theta$ for each
  ergodic $f$-invariant probability measure $\mu$ supported in
  $\Lambda$ and satisfying $h_\mu(f)>h$.
\end{maincorollary}

\begin{remark}[the SPR condition]
  Compared with the SPR property presented in~\cite{buzcrosar25},
  Corollaries~\ref{mcor:PRec} and~\ref{mcor:hWus} state a similar
  property \emph{under the assumption that the ergodic probability
    measure is ergodic}, while the SPR property demands that all
  ergodic measures with large entropy be hyperbolic.
\end{remark}

\subsection{Comments and examples}
\label{sec:comments-conjectures}

Corollary~\ref{mcor:hWus} is mainly a consequence of Ruelle's
Inequality~\cite{Ru78} together with the fact that, for surface
diffeomorphisms, any hyperbolic non-atomic probability measure $\mu$
satisfies $N(f,\mu)=1$.

All the classical properties that can be deduced from
Theorem~\ref{mthm:PesinC1} for the non-atomic hyperbolic measure
$\mu$, well-known since Katok's work~\cite{katok80}, namely
\begin{itemize}
\item shadowing and closing lemmas for trajectories in a small
  neighborhood of $\supp\mu$;
\item existence of horseshoes whose
  \begin{itemize}
  \item periodic measures approximate $\mu$;
  \item topological entropy approximates the metric entropy of $\mu$;
    and
  \item periodic orbits have expansion/contraction rates approximating
    the Lyapunov exponents of $\mu$;
  \end{itemize}
\end{itemize}
follow from the constructions described and adapted in this text, as
already recently presented by Cao-Mi-Zou~\cite{caomizou2025a}; see
also~\cite{LuzzSalas13}.

\subsubsection{Examples of application}
\label{sec:examples-application}

The results can be applied to $C^1$ diffeomorphisms endowed with a
continuous invariant splitting $E^{cs}\oplus E^{cu}$ defined on the
whole ambient manifold. That is, $Df\cdot E^*_x=E^*_{fx}$ for all
$x\in M$, $*\in\{cs,cu\}$. This is the case of the $C^1$
\emph{robustly transitive} examples of Ma\~n\'e~\cite{Man78} and
Shub~\cite{Sh71}; see also~\cite[Chapter 6]{BDV2004} for a detailed
presentation in the context of partial hyperbolic systems. This means
that there exists a $C^1$ neighborhood $\U$, on the space $\diff^1(M)$
of diffeomorphisms, so that each $g\in\U$ admits a dense positive
trajectory.

In these systems we can find an iterate $N>1$ such that for all
$x\in M$
\begin{enumerate}
\item $E^{cs}\oplus E^{cu}$ is \emph{dominated}, i.e.,
  $\|Dg^N\mid E^{cs}_x\|\cdot\|(Dg^N\mid E^{cu}_x)^{-1}\| \le 1/2$;
  and
\item either $E^{cs}$ is \emph{uniformly contracting}, that is,
  $\|Dg^N\mid E^{cs}_x\|\le1/2$;
\item or $E^{cu}$ is \emph{uniformly expanding}, i.e.,
  $\|(Dg^N\mid E^{cu}_x)^{-1}\| \le 1/2$.
\end{enumerate}
This is again a robust property, i.e., the invariant hyperbolic
splitting which depends continuously on $g$.

There are also $C^1$ robust transitive systems with a dominated
splitting with neither uniformly expanding nor uniformly contracting
invariant subspaces, see e.g. Alves et al~\cite{ABV00} and
Tahzibi~\cite{tah04}, and also~\cite{AraPi25}. These systems satisfy
only item (1) above on a $C^1$ neighborhood $\U$ in $\diff^1(M)$.

Among these we can find a $C^1$ system $f_0\in\U$ which is \emph{not
  H\"older}-$C^1$. Moreover, after a $C^1$ perturbation, we obtain a
$C^1$ diffeomorphism $f_1$ with a \emph{continuous and non-dominated
  splitting} (e.g. by perturbing one of the fixed points such that the
dominating condition breaks down while keeping the globally defined
invariant splitting\footnote{E.g., after slowing the central-expanding
  and central-contracting directions so that the resulting fixed point
  has a neutral eigenvalue along both invariant directions;
  see~\cite[Chapter 6]{BDV2004}}). This map $f_1$ is in the setting of
the main theorems: we can apply our results to any ergodic
$f_1$-invariant probability measure which is non-atomic and
hyperbolic, with negative Lyapunov exponents along $E^{cs}$ and
positive Lyapunov exponents along $E^{cu}$ almost everywhere.

\subsubsection{Extensions}
\label{sec:conjectures}

In view of the examples above, under suitable robust conditions on
existence of continuous splitting $E^{cs}\oplus E^{cu}$ for
diffeomorphisms in a $C^1$-neighborhood $\U$ of $f$ and in a
neighborhood $U$ of an invariant set, the conclusions of
Theorem~\ref{mthm:PesinC1} and Corollaries~\ref{mcor:PRec}
and~\ref{mcor:hWus} also hold uniformly. That is, the rate constants,
and the mass of the coherent hyperbolic block can be assumed constant,
for all non-atomic hyperbolic ergodic invariant measures, with the
same given parameters $N\ge1$ and $\chi(\mu)>0$, and whose Oseledets
splitting is a restriction of $E^{cs}\oplus E^{cu}$.

In~\cite{buzcrosar25} Buzzi et al. deduce many consequences of the SPR
property for $C^{1+}$ diffeomorphisms: existence and finiteness of
measures of maximal entropy and their exponential mixing; and that any
\(C^{\infty}\) diffeomorphism \(f\) of a closed surface with
$\htop(f)>0$ has the SPR property.

Our results, applied to H\"older-$C^1$ diffeomorphisms, enable us to
extend the classical Pesin's Nonuniformly Hyperbolic Theory, obtaining
the SPR property for all surface diffeomorphisms of class $C^{1+}$
with positive topological entropy. Without dimensional restriction, it
is also possible to show the existence of at most finitely many
measured homoclinic classes, among the ergodic invariant non-atomic
\emph{and hyperbolic} probability measures sharing the same parameters
$N\ge1$ and $\chi(\mu)>0$. This is the subject of an ongoing
work~\cite{AraPi27}.

\subsection{Organization of the text}
\label{sec:organization-text}

We present auxiliary results in Section~\ref{sec:hyperb-dominat-measu}
and construct the invariant manifolds in
Section~\ref{sec:long-unstable-manifo} proving
Theorem~\ref{mthm:PesinC1}. In Section~\ref{sec:proof-corollaries} we
deduce Corollaries~\ref{mcor:PRec} and~\ref{mcor:hWus}.

\subsection*{Acknowledgements}

We thank the Mathematics and Statistics Institute of the Federal
University of Bahia (Brazil) for its support of basic research and
CNPq (Brazil) for partial financial support.


\section{Auxiliary results}
\label{sec:hyperb-dominat-measu}

Here we present the tools used in the proofs of the main results.  In
this section we assume that $f$ is a $C^1$ diffeomorphism with an
ergodic $f$-invariant probability measure with no zero Lyapunov
exponents, and construct a \emph{coherent hyperbolic block}.





\subsection{Non-uniform expansion and/or contraction}
\label{sec:non-uniform-expans}

The following notions imply non-negative Lyapunov exponents and have
been used to obtain physical measures and study their statistical
properties since~\cite{BoV00,ABV00}.

\subsubsection{Non-uniform hyperbolicity}
\label{sec:non-uniform-expans-1}

We say that the unstable subbundle $E^{u}$ is \emph{non-uniformly
  expanding} (with respect to a measure $\mu$) if we can find $c_u>0$
and a subset $H_u$ with $\mu(H_u)>0$ so that
\begin{align}\label{eq:NUE0}
  \limsup\nolimits_{n\to\infty} S_n^f\phi^u(x)/n < -c_u,
  \quad\text{for } x\in H_u.
\end{align}
We say that the stable bundle $E^s$ is \emph{non-uniformly
  contracting} (with respect to a measure $\mu$) if we can find
$c_s>0$ and a subset $H_s$ with $\leb(H_s)>0$ so that
\begin{align}\label{eq:NUC}
  \limsup\nolimits_{n\to\infty}S_n^f\phi^s(x)/n<-c_s, \quad\text{for
  $x\in H_s$}.
\end{align}
We say that a diffeomorphism $f$, with an ergodic $f$-invariant
probability measure having the splitting $E^s\oplus E^u$, so that
$E^u$ is non-uniformly expanding and $E^s$ non-uniformly contracting
 on the full $\mu$-measure subset
$H := H_u\cap H_s$, is \emph{non-uniformly hyperbolic}.

\begin{remark}[Backward time averages]
  \label{rmk:backtime}
  Since $f$ is an invertible map, properties~\eqref{eq:NUE0}
  and~\eqref{eq:NUC} are equivalent to their backward time statements,
  i.e., we may replace $f$ by $f^{-1}$ above.
\end{remark}

\subsection{Hyperbolic measures and non-uniform hyperbolicity}
\label{sec:hyperb-measur-non}

The following shows that hyperbolic measures have a non-uniformly
hyperbolic splitting for a power of the dynamics.

\begin{lemma}[Non-uniform contraction for a power]
  \label{le:NUCpower}
  Let $f$ be a $C^1$ diffeomorphism, $\mu$ be an ergodic $f$-invariant
  probability measure and $E^s$ be a $Df$-invariant continuous
  subbundle defined on $\supp\mu$. Let $\lambda_s$ be the upper
  Lyapunov exponent along $E^s$ of the measure $\mu$ as
  in~\eqref{eq:expsu}.  Then, for any $\epsilon > 0$ with
  $\lambda_s+\epsilon<0$, there exists an integer $N(\epsilon,\mu)$
  such that, for $\mu$-a.e. $x$ and each $N\ge N(\epsilon,\mu)$, the
  Birkhoff averages $S^{f^N}_k\phi_N^s(x) / Nk$ and
  $S_k^{f^{-N}}\phi^s_N(x)$ converge towards a number contained in
  $[\lambda_s,\lambda_s+\epsilon)$ when $k\nearrow\infty$.
\end{lemma}

\begin{proof}
  See~\cite[Lemma 8.4]{Abdenur2011}.
\end{proof}

\begin{remark}[Non-uniform contraction for a power and dependence of
  $\epsilon$]
  \label{rmk:NUCpower}
  Therefore, $E^s$ becomes non-uniform contracting $\mu$-a.e. for a
  power $g=f^N$, where $N=N(\epsilon,\mu)$ and $\epsilon>0$ so that
  $-c_s=N(\lambda_s+\epsilon)<0$.  The proof of~\cite[Lemma
  8.4]{Abdenur2011} shows that $N=N(\epsilon,\mu)$ is determined by
  the condition $\mu(\phi^s_N)<-c_s<0$ and so
  $N(\epsilon,\mu)\nearrow\infty$ when $\epsilon\searrow0$ (following
  Kingman's Subadditive Ergodic Theorem~\cite[Section 3.3]{ViOl16}).
\end{remark}

\begin{remark}[null exponent]\label{rmk:0exp}
    The argument does not depend on the value of $\lambda_s$: in
particular, for $\lambda_s=0$, we obtain
$S_k^{f^N}\phi^s(x)/Nk\in[0,\epsilon)$ for all sufficiently large
$k\ge1$.
  \end{remark}

Recalling~\eqref{eq:expsu}, if $\lambda_u>0$, then
$-\lambda_u=\lim\frac1n\log\|(Df^n\mid_{E^u_x})^{-1}\|$, $\mu$-a.e. $x$
and so
replacing 
$\phi_N^s(x)$ by $\phi_N^u(x)$ in the statement of
Lemma~\ref{le:NUCpower}, we conclude that for any $\epsilon>0$ there
exists $\wt{N}(\epsilon,\mu)\in\ZZ^+$ such that for $\mu$-a.e $x$ and
each $N\ge \wt{N}(\epsilon,\mu)$, the averages
$S_k^{f^N}\phi^u_N(x)/Nk$ converge towards a number in
$[-\lambda_u,-\lambda_u+\epsilon)$.

Hence, $E^{cu}$ becomes non-uniform expanding $\mu$-a.e. with respect
to a power $f^{N}$, where $N=\wt{N}(\epsilon,\mu)$ for $\epsilon>0$ so
that $c_u=N(\lambda_u-\epsilon)>0$ and $\mu(\phi^u_N)<-c_u$. We choose
for definiteness $\epsilon>0$ so that
$\lambda_s+\epsilon<0<\lambda_u-\epsilon$.
Altogether, the threshold $N$ ultimately depends on $\mu$,
$\lambda_s$ and $\lambda_u$, and we obtain the following.

\begin{proposition}[Hyperbolic measure is non-uniformly
  hyperbolic]
  \label{pr:NUEfrompos}
  Let $f$ be a $C^1$ diffeomorphism, $\mu$ be an ergodic $f$-invariant
  probability measure and $T_{\supp \mu}M=E^{cs}\oplus E^{cu}$ be a
  $Df$-invariant continuous splitting such that
  $\lambda_s<0<\lambda_u$. Then there exists
  $N=N(f,\mu,\lambda_s,\lambda_u)\in\ZZ^+$ so that $f^N$ is
  non-uniformly hyperbolic with respect to $\mu$, that is
  both~\eqref{eq:NUE0} and~\eqref{eq:NUC}, with
  $c_u=N(\lambda_u-\epsilon)$ and $c_s=-N(\lambda_s+\epsilon)$, hold
  on a full $\mu$-measure subset with respect to the iterates of
  $g:=f^N$ and also of $g^{-1}$.
\end{proposition}


\subsection{Hyperbolic times}
\label{sec:hyperbolic-times-pre}

We derive uniform expansion and bounded distortion estimates from the
non-uniform expansion assumption in the center-unstable direction.

\begin{figure}[htpb]
    \includegraphics[width=9cm]{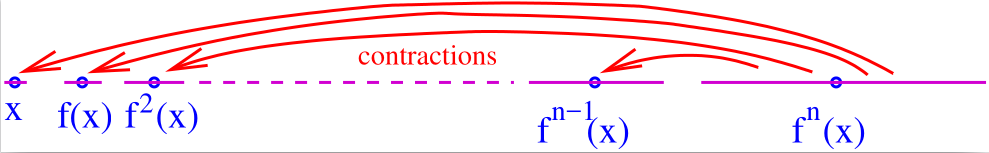}
    \caption{\label{fig:hyptime}Backward contractions along $E^u$ at
      hyperbolic times.}
  \end{figure}

We say that $n$ is a $\sigma$-\emph{hyperbolic time} for $x\in U$ if
$0<\sigma<1$ and
\begin{align*}
  S_k\phi^u(f^{n-k+1}x) \le k \log\sigma, \quad  0\le k<n.
\end{align*}
In this case, $Df^{-k} \mid E^u_{f^{n}(x)}$ is a contraction for
every $1\le k \le n$; see Figure~\ref{fig:hyptime}.

  The next result states the existence of hyperbolic times with
  positive asymptotic frequency for points satisfying~\eqref{eq:NUE0}
  and its proof can be found in \cite[Lemma 3.1, Corollary
  3.2]{ABV00}. We set
  $\bar\phi^{u}:=\esup\{-\phi^u\}\le-\log\inf\{\|Df(x)^{-1}\|: x\in
  M\}$.

\begin{proposition}[Positive frequency of hyperbolic times]
  \label{pr:denshyp}
  For every $x$ satisfying $S_n\phi^u(x) \le -c_un$, there exist
  $\sigma_u$-hyperbolic times $1 \le n_1 < \cdots < n_l \le n$ for
  \( x \) with $l\ge\theta_u n$ and
  $\sigma_u:=e^{-7c_u/8}=e^{-7N(\lambda_u-\epsilon)/8}$, where
  \( \theta_u:=c_u/(8\bar\phi^{u}-7c_u) \).
\end{proposition}

\subsection{Reverse hyperbolic times}
\label{sec:long-reverse-hyperb}

\begin{figure}[htpb]
  \centering \includegraphics[width=9cm]{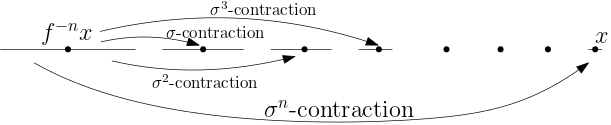}
  \caption{\label{fig:revhyptime-1}Forward contractions along $E^s$
    from $f^{-n}x$ to $x$.}
\end{figure}

We note that since $\mu$ is a $f$-invariant ergodic probability
measure, then the limit~\eqref{eq:NUC} exists $\mu$-a.e. $x$ also for
the inverse transformation $f^{-1}$, that is
\begin{align*}
  \lim_{n\to+\infty} \frac1n S_n^{f^{-1}}\phi^s(x)
  =
  \lim_{n\to+\infty} \frac1n\sum\nolimits_{j=1}^n\phi^s(f^{-j}x)<-c_s,
  \quad \mu-\text{a.e.} x.
\end{align*}
We may then find ``hyperbolic times'' in this setting, that is,
times $n\ge1$ so that 
\begin{align*}
  \sum\nolimits_{i=0}^{k-1} \phi^s(f^{-(n-k+i)}x) < -7 k c_s/8, \quad 0<k\le n;
\end{align*}
or equivalently
\begin{align*}
  \|Df^k\mid E^s_{f^{-n}x}\|
  \le
  \prod\nolimits_{i=0}^{k-1}\|Df\mid E^s_{f^{-n+k-i}x}\| \le e^{-k \cdot
  7c_s/8},
  \quad 0< k \le n.
\end{align*}
In this case we say that $n$ is a \emph{reverse hyperbolic time}; see
Figure~\ref{fig:revhyptime-1}.

To ensure the existence of these times in our setting we use the
following.

\begin{lemma}[Pliss Lemma; see e.g. Chapter IV.11 in~\cite{Man87}]
  \label{le:pliss}
  Let $L\ge c_2 > c_1 >0$ and $\theta={(c_2-c_1)}/{(L-c_1)}$. Given
  real numbers $a_1,\ldots,a_N$ satisfying
  $ \sum_{j=1}^N a_j \ge c_2 N$ and $a_j\le L$ for $1\le j\le N$,
  there are $\ell>\theta N$ and $1<n_1<\ldots<n_\ell\le N$ such that
  $ \sum_{j=n+1}^{n_i} a_j \ge c_1\cdot(n_i-n) \;\;\mbox{for each}\;\;
  0\le n < n_i, \; i=1,\ldots,\ell.  $
\end{lemma}

We set $c_2=c_s$, $c_1=7c_2/8$,
$L=\bar\phi^{s}:=\esup\{-\phi^s\}\le-\log\inf\{\|Df(x)\|:x\in M\}$
and we define $a_j=-\log\|Df\mid E^{cs}_{f^{-j}x}\|$. Then, for $N=n$
so that $S_n^{f^{-1}}\phi^s(x)<-c_s$, Pliss Lemma~\ref{le:pliss}
ensures that there are $\ell>\theta_s N$ and $1<n_1<\dots<n_\ell\le n$
which are reverse hyperbolic times, as follows.

\begin{proposition}[Positive frequency of reverse hyperbolic times]
  \label{pr:densrevhyp}
  For every $x$ satisfying $S^{f^{-1}}_n\phi^s(x) \le -c_sn$, there
  exist $\sigma_s$-reverse hyperbolic times
  $1 \le n_1 < \cdots < n_l \le n$ for \( f^{-n_i}x, i=1,\dots,l \)
  with $l\ge\theta_s n$ and
  $\sigma_s:=e^{-7c_s/8}=e^{7N(\lambda_s+\epsilon)/8}$, where
  $\theta_s=c_s/(8\bar\phi^s-7c_s)>0$.
\end{proposition}

\subsection{(Reverse) Dominated times}
\label{sec:dominated-times}

Non-uniform hyperbolicity~\eqref{eq:NUE0} and~\eqref{eq:NUC} for $\mu$
ensures that
\begin{align*}
  \lim_{n\to\infty}\frac1n S_n^f(\phi^s+\phi^u)(x)<-c_s-c_u<0,
  \quad\mu-\text{a.e. } x
\end{align*}
and by $\mu$-invariance with respect to the invertible $f$ we also
have
\begin{align*}
  \lim_{n\to+\infty}\frac1n S_n^{f^{-1}}(\phi^s+\phi^u)(x)
  =
  \lim_{n\to+\infty}\frac1n\sum\nolimits_{j=1}^n(\phi^s+\phi^u)(f^{-j}x)
  <-c_s-c_u<0,
  \quad \mu-\text{a.e.} x.
\end{align*}
Hence, we define a $\sigma_s\sigma_u$-\emph{reverse dominated time}
$n>1$ for $f^{-n}x$ so that
\begin{align*}
  \frac{\|Df^k\mid E^s_{f^{-n}x}\|}{\|(Df^k\mid E^u_{f^{-n}x})^{-1}\|}
  \le
  \prod_{i=0}^{k-1}\frac{\|Df\mid E^s_{f^{-n+i}x}\|}
  {\|(Df\mid E^u_{f^{-n+i}x})^{-1}\|^{-1}}
  \le
  e^{-k \cdot  7(c_s+c_u)/8},
  \quad 0< k \le n,
\end{align*}
since
$\sigma_s\sigma_u:=e^{-7(c_s+c_u)/8}=e^{7N(\lambda_u-\lambda_s-2\epsilon)/8}$.
Analogously, we define a $\sigma_s\sigma_u$-\emph{dominated time}
$n>1$ for $x$ so that
\begin{align*}
  \frac{\|Df^k\mid E^s_{f^{n-k+1}x}\|}
  {\|(Df^k\mid E^u_{f^{n-k+1}x})^{-1}\|}
  \le
  \prod_{i=0}^{k-1}\frac{\|Df\mid E^s_{f^{n-i+1}x}\|}
  {\|(Df\mid E^u_{f^{n-i+1}x})^{-1}\|^{-1}}
  \le
  e^{-k \cdot  7(c_s+c_u)/8},
  \quad 0< k \le n,
\end{align*}
and we obtain the following.

\begin{proposition}[Positive frequency of (reverse) dominated times]
  \label{pr:densdomtimes}
  For every $x$ and $n>0$ satisfying 
  \begin{itemize}
  \item $S^{f^{-1}}_n(\phi^s+\phi^u)(x) \le -(c_s+c_u)n$, there exist
    $\sigma_s\sigma_u$-reverse dominated times
    $1 \le n_1 < \cdots < n_l \le n$ for \( f^{-n_i}x, i=1,\dots,l \)
    with $l\ge\theta_d n$;
  \item $S^{f}_n(\phi^s+\phi^u)(x) \le -(c_s+c_u)n$, there exist
    $\sigma_s\sigma_u$-dominated times 
    $1 \le n_1 < \cdots < n_l \le n$ for \( x \) with
    $l\ge\theta_d n$;
  \end{itemize}
  where
  $\theta_d=(c_s+c_u)/(8(\bar\phi^s+\bar\phi^u)-7(c_s+c_u))>0$.
\end{proposition}

\subsection{Schedules and coherent blocks}
\label{sec:schedul-omega-limits}

The following results from~\cite{Pinho2011} and~\cite{pinheiro20} will
be used as tools in the proofs of the main theorems.

A \emph{schedule} of events is a measurable map $\cU:M\to 2^{\ZZ^+_0}$
which is \emph{asymptotically invariant} if for $x\in U$
\begin{enumerate}
\item $\#\cU(x)=\infty$; and
  \item there exist $a_x,b_x\in\ZZ^+$, $a_x<b_x$ such that
  $\sigma^{a_x}\cU(x)=\sigma^{b_x}\cU(f(x))$ (where
  $\sigma:2^{\ZZ^+_0}\to 2^{\ZZ^+_0}$ is the left shift on sequences).
\end{enumerate}
The asymptotically invariant schedule $\cU=(\cU(x))_{x\in U}$ has {\em
  positive frequency} if for each $x\in U$ it satisfies
$
  d^+(\cU(x))
  :=
  \limsup\nolimits_{n\nearrow\infty}\frac1n\#\big(\cU(x)\cap[0,n)\big)
  >0.
  $
  
A schedule of events $\cU=(\cU(x))_{x\in U}$ is \emph{coherent} if it
satisfies the following properties:
\begin{enumerate}
\item if $n\in\cU(x)$ then $n-j\in\cU(f^j(x))$ for every $x\in\U$ and
  $n>j\ge0$; and
\item if $n\in\cU(x)$ and $m\in\cU(f^n(x))$, then $n+m\in\cU(x)$ for
  every $x\in U$ and $n,m\ge1$.
\end{enumerate}

We define the \emph{$f$-coherent block for $\cU$} or, for short, the
\emph{$\cU$-block}, as
\begin{align*}
  B_{\cU}
  :=
  \big\{x\in M:
  j\in\cU(f^{-j}(x)), \,\forall j\ge0\big\}.
\end{align*}

\begin{remark}[examples of coherent schedules of events]
  \label{rmk:excoherent}
  The schedules of events $\cU,\cD:M\to2^{\ZZ^+_0}$ given by,
  respectively, hyperbolic times and dominated times, are $f$-coherent
  schedules of events. The schedules $\CS,\cR:M\to2^{\ZZ^+_0}$ given
  by, respectively, reverse hyperbolic times and reverse dominated
  times, are $f^{-1}$-coherent schedule of events. All of these
  schedules have positive frequency.
\end{remark}

\begin{theorem}\cite[Theorem 6.4]{pinheiro20}
  \label{thm:blockpositive}
  Let $f:M\to M$ be bimeasurable and invertible.
  If $\mu$ is an ergodic $f$-invariant probability on $M$ and
  $\U:M\to 2^{\ZZ_0^+}$ is a coherent schedule, then
  $\mu(B_{\cU}) = d^+(\cU(x))$ for $\mu$-almost every $x\in M$.
\end{theorem}

\begin{proof}
  We give a concise version of the proof of~\cite[Theorem
  6.4]{pinheiro20} assuming that $f:M\to M$ is injective and
  bimeasurable, with a $f$-invariant ergodic probability measure $\mu$
  and a $f$-coherent schedule $\cU$ such that $d^+(\cU(x)) > 0$ for
  $\mu$-a.e. $x$. We consider coherent blocks on finite time: for each
  integer $N\ge 1$ we take
\[
    B_{\cU}^{(N)}
    :=
    \left\{
        y\in \bigcap_{j=1}^N f^j(M)
        \;:\;
        j\in \mathcal U(f^{-j}(y)) \text{ for every } 1\le j\le N
    \right\}.
  \]
  Clearly $B_{\cU}^{(N+1)}\subset B_{\cU}^{(N)}$, and the coherent
  block satisfies $B_{\cU} = \bigcap_{N\ge 1} B_{\cU}^{(N)}$.

  Fix $N\ge1$ and take $k\in\cU(x)$ and $k\ge N$. Then we claim that
  $f^k(x)\in B_\cU^{(N)}$.

  Indeed, for each $1\le j\le N$, we have $0\le k-j<k$ and
  \begin{align*}
    k\in\cU(x) \implies k-(k-j)=j\in\cU(f^{k-j}x)=\cU\big(f^{-j}(f^kx)\big)
  \end{align*}
  by the $f$-coherence of $\cU$ and the injectivity of $f$. Since this
  holds for all $1\le j\le N$, we conclude that
  $f^k(x)\in B_\cU^{(N)}$, that is
  $ \{k\ge N : k\in \cU(x)\} \subset \{k\ge N : f^k(x)\in
  B_{\cU}^{(N)}\}$. This implies, in particular, that
  \begin{align}\label{eq:N+}
    \#\{1\le k\le n : k\in \cU(x)\} \le N + \#\{1\le k\le n :
    f^k(x)\in B_{\cU}^{(N)}\}
  \end{align}
  and
  $ \mu(B_{\cU}^{(N)})= \lim_{n\to\infty} \frac1n \#\{1\le k\le n :
  f^k(x)\in B_{\cU}^{(N)}\}$ by Birkhoff's Ergodic Theorem. Then,
  from~\eqref{eq:N+}, we arrive at $d^+(\cU(x))\le\mu(B_\cU^{(N)})$
  for $\mu$-a.e $x$.
  Since $B_{\cU}^{(N)}\downarrow B_{\cU}$, the continuity of measure from
  above ensures that $\mu(B_\cU)=\lim_{N\to\infty}\mu(B_\cU^{(N)})\ge
  d^+(\cU(x))$ for $\mu$-a.e. $x$.

  Conversely, if $f^k(x)\in B_\cU$ for some $k\ge1$, since
  $B_\cU\subset B_\cU^{(k)}$, we have by definition and by injectivity
  $k\in\cU(f^{-k}f^kx) = \cU(x)$. That is,
  $ \{k\ge 1 : f^k(x)\in B_{\cU}\} \subset \cU(x)$. Again, by the
  Ergodic Theorem, we have for $\mu$-a.e. $x$
  \begin{align*}
    \mu(B_\cU)=
    \lim_{n\to\infty}  \frac1n
    \#\{1\le k\le n : f^k(x)\in B_{\cU}\}
    \le
    \limsup_{n\to\infty}  \frac1n\#(\cU(x)\cap[0,n))=d^+(\cU(x))
  \end{align*}
  concluding that $\mu(B_\cU)\le d^+(\cU(x))$ almost everywhere, and
  completing the proof.
\end{proof}

\subsubsection{Hyperbolic times coherent block}
\label{sec:hyperb-coherent-bloc}

The schedule $\cU$ of hyperbolic times admits a corresponding block
$B_{\cU}$ so that its points $x$ satisfy $j\in\cU(f^{-j}x)$ for
all $j\ge0$, that is, $f^{-j}x$ admits $j$ as an hyperbolic time. This
means that we have \emph{backward contractions along $E^u$ from $x$ to
  $f^{-j}x$ for each $j\ge1$.}

\subsubsection{Reverse hyperbolic times coherent block}
\label{sec:reverse-hyperb-coher}

The schedule $\CS$ of reverse hyperbolic times is $g$-coherent for
$g:=f^{-1}$ with positive frequency.

Points $x$ in the corresponding reverse hyperbolic block $B_{\CS}$
satisfy $j\in\CS(g^{-j}x)$ for all $j\ge0$, that is $j\in \CS(f^jx)$
and so $0$ \emph{becomes a reverse hyperbolic time with respect to all
  $j>0$}: we have forward contractions along $E^s$ from $x$ to $f^jx$
for each $j\ge1$.

\begin{figure}[htpb]
  \centering \includegraphics[width=9cm]{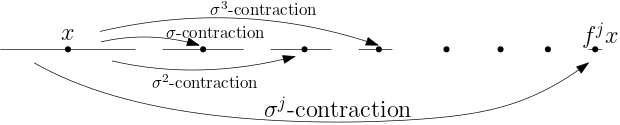}
  \caption{\label{fig:revhyptimelong} Forward contractions along $E^s$
    from $x$ to $f^jx$ for any $j>0$, for $x$ in a coherent block of
    reverse hyperbolic times.}
\end{figure}

We say that $x\in B_{\CS}$ is a point with a \emph{long reverse
  hyperbolic time}; see Figure~\ref{fig:revhyptimelong}.

\subsubsection{(Reverse) Dominated times coherent block}
\label{sec:dominat-coherent-blo}

Similarly, for the schedule $\cD$ of dominated times, we have a
similar situation as in Figure~\ref{fig:revhyptimelong}, replacing the
contraction along $E^s$ by the contraction of the value of
$\phi^s+\phi^u$ from $x$ to $f^jx$ for any $j\ge1$. We say that
$x\in B_{\cD}$ is a point with \emph{forward long dominated time} in
the \emph{dominated coherent block}.

Analogously, for the schedule $\cR$, we have a similar situation to
Figure~\ref{fig:revhyptime-1}, and we say that $x\in B_{\cR}$ is a
point with \emph{forward long reverse dominated time} in the
\emph{reverse dominated coherent block}.

\subsection{(Reverse) Dominating and (un)stable coherent blocks}
\label{sec:hyperbolic-block}

The following is very similar to~\cite[Theorem B.5]{pinheiro20}, but
stronger since the bounds obtained on products of norms, for iterates
of a fixed power $g$ of $f$, are stronger than just bounds on the norm
of the derivative of $Dg^n$.

This provides the analogous to the ``hyperbolic blocks'' of Pesin's
Theory, but stronger since we have a precise lower bound on the mass
of the block, together with estimates on the product of norms of the
derivative using the Riemannian norm, instead of the Lyapunov norms
from Oseledets' Theorem.

\begin{theorem}[Existence of coherent blocks]
  \label{thm:hypblock}
  Let $f:M\circlearrowleft$ be a $C^1$ diffeomorphism admitting an
  ergodic non-atomic $f$-invariant probability measure $\mu$ which is
  hyperbolic and whose hyperbolic Oseledets splitting admits a
  continuous extension $TU=E^s\oplus E^u$ to a neighborhood $U$ of
  $\supp\mu$.  Then there exist
  \begin{itemize}
  \item constants $\theta_s,\theta_u,\theta_d\in(0,1)$ (depending only
    on $f$ and on $\chi(\mu)=\max\{-\lambda_s,\lambda_u\}$);
  \item constants $C,c,C_1,C_2>0, 0<\sigma_u,\sigma_s<1$ and
    integers $\ell_1,\ell_2,\ell_3\ge0$ and $N\ge1$ (depending on
    $f$, on $\mu$ and on $\chi(\mu)$);
  \end{itemize}
  together with measurable subsets $B^*\subset\supp\mu$ with
  $\mu(B^*)>\theta_*, *\in\{s,u,d,r\}$ such that for $g:=f^N$ and each
  $n\ge1$
  \begin{enumerate}
  \item $x\in B^u \implies \prod_{i=1}^n\|(Dg\mid
    E^u_{g^{-i}x})^{-1}\|\le C\sigma_u^n$ ($n$ is a
    $\sigma_u$-hyperbolic time for $g^{-n}x$);
  \item
    $x\in B^s\implies \prod_{i=0}^{n-1}\|Dg\mid E^s_{g^ix}\| \le
    C\sigma_s^n$ ($n$ is a $\sigma_s$-reverse hyperbolic time for
    $x$);
  \item
    $x\in B^d\implies \prod_{i=0}^{n-1} \frac{\|Dg\mid
      E^s_{g^ix}\|}{\|(Dg\mid E^u_{g^i x})^{-1}\|^{-1}} \le
    c(\sigma_u\sigma_s)^n$ ($n$ is a $\sigma_s\sigma_u$-dominated time
    for $x$).
  \item
    $x\in B^r\implies \prod_{i=1}^{n} \frac{\|Dg\mid
      E^s_{g^{-i}x}\|}{\|(Dg\mid E^u_{g^{-i} x})^{-1}\|^{-1}} \le
    c(\sigma_u\sigma_s)^n$ ($n$ is a $\sigma_s\sigma_u$-reverse
    dominated time for $g^{-n}x$).
  \end{enumerate}
  Moreover, the subsets $\cH_u:=B^u\cap g^{\ell_1}B^r$;
  $\cH_s:= B^s\cap g^{-\ell_2}B^d$ and
  $\cH_{su}:=\cH_u\cap g^{-\ell_3}\cH_s$ satisfy
  $\mu(\cH_u)>\theta_d\theta_u/2$; $ \mu(\cH_s)>\theta_d\theta_s/2$ and
  $\mu(\cH_{su})>\theta_d^2\theta_s\theta_u/2$.

  In addition, defining $\|w\|_\ell=\|Df^\ell v\|$ for any fixed
  $\ell\in\ZZ^+$ we have, for each $n\ge1$
  \begin{enumerate}[resume]
  \item
    $\|Dg^n\mid E^s_x\|_{\ell_3}\le C_1 \prod_{i=0}^{n-1}\|Dg\mid
    E^s_{g^ix}\|\le C \sigma_s^n$ and (3) for all $x\in\cH_{su}$.
  \end{enumerate}
\end{theorem}

\begin{remark}[Riemann equivalent norms]
\label{rmk:Riemequiv}
The norm $\|\cdot\|_{\ell_3}$ is a Riemannian
norm equivalent to the Riemannian norm $\|\cdot\|$ of $M$.
\end{remark}


\begin{proof}[Proof of Theorem~\ref{thm:hypblock}]
  From Proposition~\ref{pr:NUEfrompos} we have $g=f^N$, which is
  non-uniformly hyperbolic on a full $\mu$-measure subset for some
  $N=N(f,\mu)\in\ZZ^+$. However, $\mu$ might not be $g$-ergodic. From
  \cite[Lemma 3.13]{Pinho2011}, since $\mu$ is $f$-ergodic, we
  decompose
  \begin{align}
    \label{eq:ergpower}
    \mu=(\nu+f_*\nu+\cdots+f_*^{k-1}\nu)/k,
  \end{align}
  where $k\in\ZZ^+$ divides $N$ and $\nu$ is $f^k$-invariant,
  $g$-invariant and $g$-ergodic.

  We consider the asymptotically invariant and coherent schedule $\CS$
  of reverse $\sigma_s$-hyper\-bolic times for $g^{-1}$ (recall
  Subsection~\ref{sec:long-reverse-hyperb}); $\U$ of
  $\sigma_u$-hyperbolic times for $g$; $\cD$ of
  $\sigma_s\sigma_u$-dominated times for $g$; and $\cR$ of
  $\sigma_s\sigma_u$-reverse dominated times for $g^{-1}$; defined for
  $\nu$-a.e.  $x\in\supp(\mu)$.
 
  From Theorem~\ref{thm:blockpositive}, we obtain that the
  corresponding $g$-coherent blocks $B^s_k:=B_{\CS}$;
  $B^u_k:=B_{\U}$; $B^d_k:=B_{\cD}$ and $B^r_k:=B_{\cR}$ satisfy
  \begin{align*}
    \nu(B^s_k)=d^+(\CS) > \theta_s
    \qand
    \nu(B^u_k)=d^+(\U) > \theta_u
    \qand
    \nu(B^d_k)=\nu(B^r_k)=d^+(\cD) > \theta_d.
  \end{align*}
  Here $\theta_s,\theta_u,\theta_d\in(0,1)$ are the lower bounds for
  the asymptotic density of Pliss times, which depend on $f$ and the
  values $\lambda_s,\lambda_u$, from the proof of
  Proposition~\ref{pr:NUEfrompos}. More precisely, setting
  $\bar\phi^u(g):=\log\esup_{\nu} \|(Dg\mid E^u_x)^{-1}\|^{-1}$ and
  $\wt{\phi}^u(g):=\log\esup_{\nu}\|Dg\mid E^u_x\|$ we have from
  Lemma~\ref{le:pliss} 
  \begin{align}
    \theta_u>\theta_u(Df,\lambda_u)
    &:=
      \frac{N\lambda_u/2-N\lambda_u\cdot(7/16)}
      {\bar\phi^u(g)-N\lambda_u\cdot(7/16)} 
    =\nonumber
      \frac{\lambda_u}
      {16\bar\phi^u(g)^{1/N}-7\lambda_u}
    \\
    &\ge\label{eq:thetau}
      \frac{\lambda_u}
      {16\wt{\phi}^u(g)^{1/N}-7\lambda_u}
    \ge
      \frac{\lambda_u}
      {16\wt{\phi}^u(f)-7\lambda_u};
  \end{align}
  which depends on $Df$ and $\lambda_u$ only. With analogous
  arguments, after setting
  $\bar\phi^s:=\log\esup_{\nu} \|(Df\mid E^s_x)^{-1}\|$ and
  $\bar\phi^{su}:=\log\esup_{\nu}\big(\|(Df\mid E^s_x)^{-1}\|\cdot
  \|Df\mid E^u_x\|\big)$, we get
  \begin{align}\label{eq:thetasd}
    \theta_s>\theta_s(Df,\lambda_s)
    &:=
      \frac{-\lambda_s}
      {16\bar\phi^s+7\lambda_s};
      \qand
    \theta_d>\theta_d(Df,\lambda_s,\lambda_u)
    :=
      \frac{\lambda_u-\lambda_s}
      {16\bar\phi^{su} -7(\lambda_u-\lambda_s)}.
  \end{align}

\begin{remark}[uniform bounds on asymptotic frequencies]
    \label{rmk:unifbddfreqmass}
    Since $f$ is a diffeomorphism of a compact manifold, we may find
    absolute bounds on these essential suprema \emph{not depending on
      $\nu$ nor on $E^s, E^u$, nor on $N$}. Indeed, letting
    $L_0:=\sup_{x\in\supp\mu}\|Df(z)\|$ and
    $L_1:=\sup_{x\in\supp\mu}\|Df(z)^{-1}\|$, then
    $\wt{\phi^u}(f) \le L_0$; $\bar\phi^s\le L_1$ and
    $\bar\phi^{su}\le L_0L_1$. Hence, the bounds on $\theta_*$,
    $*\in\{u,s,d,r\}$ depend only on $f$ and $\chi(\mu)$. Moreover,
    these bounds tend to $0$ when $\chi(\mu)\searrow0$.
  \end{remark}

  We set $B^*=\cup_{i=0}^{k-1}f^i(B_k^*)$ so that $\mu(B^*)>\theta_*$
  for $*\in\{s,u,d,r\}$ by definition of $\nu$, as stated.  Moreover,
  since $\nu$ is $g$-ergodic and $g$ is invertible, given $\epsilon>0$
  we can find $\ell_1,\ell_2,\ell_3\in\ZZ^+$ \textbf{\emph{depending
      on $\mu$}} such that
  \begin{align*}
    \nu(\cH_u)=\nu(B^u\cap g^{\ell_1}B^r) >
    (1-\epsilon)\theta_u\theta_d
    \qand
    \nu(\cH_s)=\nu(B^s\cap g^{-\ell_2}B^d) >
    (1-\epsilon)\theta_s\theta_d;
  \end{align*}
  and also
  $\nu(\cH_{su})=\nu\big(B^u \cap g^{-\ell_1}B^r\cap g^{-\ell_3}(B^s\cap
  g^{-\ell_2}B^d) \big) >
  (1-\epsilon)^3 \theta_d^2 \theta_u \theta_s$.
  We set $\epsilon=1-2^{-1/3}$ to obtain the bounds in the statement.
  

  In addition, for $x\in B^d$ we have $f^{-h}x\in B^d_k$ for some
  $0\le h<k$, so that $x$ must satisfy item (3) of the statement with
  a constant $c>0$ dependent on $f$ and $k$, since for $i=0,\dots, n$
  \begin{align}
    \|Dg^i\mid E^s_x\|
    &=\nonumber
      \|Dg^i\circ(Df^h\mid E^s_{f^{-h}x})\circ(Df^h\mid E^s_{f^{-h}x})^{-1}\|
    \\
    &\le
      \|Df^h\circ(Dg^i\mid E^s_{f^{-h}x})\|\cdot
      \|(Df^h\mid E^s_{f^{-h}x})^{-1}\|
    \le \label{eq:DgEs}
      L_0^h\cdot L_1^h\cdot \|Dg^i\mid E^s_{f^{-h}x}\|.
  \end{align}
  Analogously, we get
  \begin{align}
    \label{eq:DgEu}
  \|(Dg^i\mid E^u_x)^{-1}\|\le (L_0L_1)^h\|(Dg^i\mid
  E^u_{f^{-h}x})^{-1}\|
  \end{align}
  and we may take $c=(L_0L_1)^{2N}$. Similarly, we get items (1)-(2)
  with a constant $C=(L_0L_1)^{N}$ for $x\in B^u$ or $x\in B^s$,
  respectively.

  Moreover, $x\in\cH_u$ ensures that
  $x\in f^h(B^u_k)\cap g^{-\ell_1}f^j(B^r_k)$ for $0\le h,j<k$.  Then
  $g^{\ell_1}f^{-j}x\in B^u_k$ and from~\eqref{eq:DgEu}
\begin{align*}
  \|(Dg^n\mid  E^u_x)^{-1}\|_{\ell_1}
  &=
    \|Dg^{\ell_1}(Dg^n\mid  E^u_x)^{-1}\|
    \le
    L_0^{N\ell_1} \|(Dg^n\mid  E^u_x)^{-1}\|
  \\
  &=
    L_0^{N\ell_1}(L_0L_1)^j\|(Dg^n\mid  E^u_{f^{-i}x})^{-1}\|
    \le
    L_0^{N\ell_1}(L_0L_1)^j\cdot \sigma_u^n.
\end{align*}
where we used that
$\sup_{z\in\supp\mu}\|Dg^{\ell_1}(z)\|\le
\sup_{z\in\supp\mu}\|Df(z)\|^{N\ell_1}$.  For $x\in\cH_s$ we have
$x\in f^h(B^s_k)\cap g^{-\ell_2}f^j(B^d_k)$ for some $0\le h,j<k$, so
$f^{-h}x\in B^s_k$; and if $x\in\cH_{su}$ then $f^{\ell_3-h}x\in
B^s_k$. Then, from~\eqref{eq:DgEs}
  \begin{align*}
    \|Dg^n\mid E^s_x\|_{\ell_3}
    &=
    \|Dg^{\ell_3}\circ Dg^n\mid E^s_{x}\|
    \le
    L_0^{N\ell_3} \|Dg^n\mid E^s_{x}\|
    \\
    &\le
      L_0^{N\ell_3} (L_0L_1)^j
      \|Dg^n\mid E^s_{f^{-j}x}\|
      \le
     L_0^{N\ell_3} (L_0L_1)^j\cdot\sigma_s^n.
  \end{align*}
  This completes the proof, setting $C_1=L_0^{N\ell_3}C$.
\end{proof}

\begin{corollary}[coherent blocks are compact subsets]
  \label{cor:cohcomp}
  The coherent blocks $B^d, B^u, B^s,B^r$ as well as
  $\cH_u, \cH_s, \cH_{su}$, obtained in Theorem~\ref{thm:hypblock},
  are compact subsets.
\end{corollary}

\begin{proof}
  Let $x^k\in B^d$ be a sequence converging to
  $x=\lim_{k\to\infty}x^k$ in the closure of $B^d$. Then for every
  $n\ge1$ we have item (3) of Theorem~\ref{thm:hypblock} with $x^k$ in
  the place of $x$. Since the splitting is continuous by assumption,
  for each fixed $n\ge1$ we obtain
  \begin{align*}
    \prod\nolimits_{i=0}^{n-1} \frac{\|Dg\mid
    E^s_{g^ix}\|}{\|(Dg\mid E^u_{g^i x})^{-1}\|^{-1}}
    =
    \lim_{k\to\infty}
    \prod\nolimits_{i=0}^{n-1} \frac{\|Dg\mid
    E^s_{g^i x^k}\|}{\|(Dg\mid E^u_{g^i x^k})^{-1}\|^{-1}}
    \le
    c(\sigma_u\sigma_s)^n.
  \end{align*}
  This moreover holds for arbitrary $n\ge1$. Hence, we see that
  $x\in B^d$ and so $B^d$ is a closed subset of $M$.  Analogously for
  $B^u$, $B^s$ and $B^r$.  Then $\cH_s,\cH_u,\cH_{su}$ are also closed
  subsets following the same argument, since they are subsets of
  either $B^d$ or $B^r$ and $f$ is a diffeomorphism.  Because $M$ is
  compact, then all these closed sets are also compact.
\end{proof}

\subsection{Extending dominating and hyperbolic times to small
  dynamical balls}
\label{sec:extend-dominat-hyper}

One of the key advantages of passing from Lyapunov exponents to
average expansion/contraction on hyperbolic/dominated times, is the
persistence of their properties for uniformly nearby trajectories, as
follows.

Since the neighborhood $U$ is relatively compact, by continuity of the
extended splitting $E^{cs}\oplus E^{cu}$ on $U$, there exists
$\delta_0>0$ so that for all $x,y\in U$ with $d(x,y)<\delta_0$ we have
\begin{align*}
  | \phi^*_N(y) - \phi^*_N(x)| \le \min\{c_u,c_s\}/4.
\end{align*}
  As usual, we write for $x\in M$ and $n>1$
  \begin{align*}
    B^g_n(x,\delta_0):=\{y\in M: d(g^i y, g^ix)<\delta_0, i=0,\dots,n-1\}
  \end{align*}
  the $(\delta_0,n)$-dynamical ball around $x$ for $g$. Then it is
  easy to check the following.
  
\begin{lemma}
  \label{le:dynball}
  For any given fixed $n\in\ZZ^+$, 
  \begin{enumerate}[(A)]
  \item if $y\in B_n^g(x,\delta_0)$ and $0<k\le n$ and
    \begin{enumerate}[(i)]
    \item $x\in B^s$, then
      $\prod_{i=0}^{k-1}\|Dg\mid E^s_{g^iy}\| \le C\sigma_s^{3k/4}$;
      and
    \item $x\in B^d$, then
      $\prod_{i=0}^{k-1} \frac{\|Dg\mid E^s_{g^iy}\|}{\|(Dg\mid
        E^u_{g^i y})^{-1}\|^{-1}} \le c(\sigma_u\sigma_s)^{3k/4}$.
    \end{enumerate}
  \item if $y\in B_n^{g^{-1}}(g^{-1}x,\delta_0)$ and $0<k\le n$ and
    \begin{enumerate}[(i)]
    \item $x\in B^u$, then
      $\prod_{i=1}^k\|(Dg\mid E^u_{g^{-i}y})^{-1}\|\le
      C\sigma_u^{3k/4}$; and
    \item $x\in B^r$, then
      $\prod_{i=1}^{k} \frac{\|Dg\mid E^s_{g^{-i}y}\|}{\|(Dg\mid
        E^u_{g^{-i} y})^{-1}\|^{-1}} \le c(\sigma_u\sigma_s)^{3k/4}$.
    \end{enumerate}
  \end{enumerate}
\end{lemma}

\section{Long (un)stable manifolds on coherent hyperbolic blocks}
\label{sec:long-unstable-manifo}

Let $f:M\circlearrowleft$ be a $C^1$ diffeomorphism with a non-atomic
ergodic hyperbolic $f$-invariant probability measure $\mu$, whose
hyperbolic splitting admits a continuous $Df$-invariant extension
$TU=E^{cs}\oplus E^{cu}$ to a neighborhood $U$ of the support
$\supp\mu$. We have $E^{cs}_x=E^s_x$ and $E^{cu}_x=E^u_x$ for
$\mu$-a.e. $x$.

\subsection{Center (un)stable cones}
\label{sec:center-unstable-cone}

From the existence of the continuous invariant splitting on $U$, for
small $a>0$ we find center-unstable and center-stable cones for each
$x\in U$
\begin{align*}
  C^{cu}_a(x)
  &:=
    \{ v=v^s+v^c : v^s\in E^{cs}_x, v^c\in E^{cu}_x, \|v^s\|\le a\|v^c\|\}, \qand
  \\
  C^{cs}_a(x)
  &:=
    \{ v=v^s+v^c : v^s\in E^{cs}_x, v^c\in E^{cu}_x,  \|v^c\|\le a\|v^s\|\},
\end{align*}
We say that an embedded $C^1$ disk
$\Sigma$ is a \emph{$cu$-disk} if $T_x\Sigma\subset C^{cu}_a(x)$ for
all $x\in\Sigma$ (and, analogously, a \emph{$cs$-disk} if
$T_x\Sigma\subset C^{cs}_a(x)$ for all $x\in \Sigma$).

\subsection{Center-unstable and center-stable disks as graphs}
\label{sec:center-unstable-cent}

We fix $\varrho>0$ such that the exponential map of $M$ is invertible
on $\varrho$-balls in the tangent space. That is,
$\exp_x: B(0,\varrho)\subset T_xM\to M$ is a diffeomorphism with its
image for all $x\in M$, where $B(0,\varrho)$ denotes
$\{w\in T_xM: \|w\|<\varrho\}$.  Since $E^{cs}\oplus E^{cu}$ is
continuous, then there exists $\delta>0$ so that
\begin{align}\label{eq:localgraph}
  d(z,y)<\delta \implies
  D(\exp_y^{-1})\cdot E^{cs}_z\subset C^{cs}_{1/2}(y),
\end{align}
and, since $\exp_y$ is a smooth map, we can find $\nu>0$ so that we
also have
\begin{align*}
  D(\exp_y^{-1})\cdot C^{cs}_\nu(z)\subset C^{cs}_1(y).
\end{align*}
We assume, without loss of generality, that $\varrho$ also
satisfies~\eqref{eq:localgraph} in the place of $\delta$.

In particular, this ensures that \emph{any $cs$-disk $\Sigma$, of
  radius at least $\varrho$ through $x\in\supp\mu$, is the image of the
  graph of a function with a domain containing a $\varrho$-ball}. That
is, there exists $x\in U$ such that
$D=\exp_x\graph(\gamma^{cs}_x)$, where
$\gamma^{cs}:E^{cs}_x(\varrho)\to E^{cu}_x$ is a $C^1$-function and
$E^{cs}_x(\varrho):=\{v\in E^{cs}_x: \|v\|<\varrho\}$ is the
$\varrho$-neighborhood of the origin in the subspace $E^{cs}_x$.
Moreover, the $C^1$-function $\gamma^{cs}$ above has derivative
$D\gamma^{cs}$ with norm bounded by $1$, $\|D\gamma^{cs}\|<1$, and so
$\gamma^{cs}$ is Lipschitz:
$\|\gamma^{cs}(v)-\gamma^{cs}(u)\|\le \|v-u\|, u,v\in
E^{cs}(\varrho)$.  Analogously, the same holds for any $cu$-disk with
radius at most $\varrho$, exchanging the roles of $E^{cs}$ and
$E^{cu}$.

We observe that every such $*$-disk through a point of $\supp\mu$ with
\emph{inner radius less than $\varrho$ can be extended} to a $*$-disk
with inner radius $\varrho>0$.  Additionally, we have that
$\exp_x(E^*_x\cap B(0,\varrho))$ is a $*$-disk through $x$ with inner
radius $\varrho$, for any given $x\in \supp\mu$, and $*\in\{cs,cu\}$.

We now consider the iterates of $cu$-disks and $cs$-disks to obtain
unstable and stable manifold as accumulation disks of these iterates
in the $C^1$ topology.

\subsection{Local dynamics of center-unstable and center-stable disks}
\label{sec:dynamics-center-unst}

By applying domination together with backward contraction on points of
an unstable coherent hyperbolic block $\cH_u$, one can conclude the
following result for a disk tangent to the center-unstable cone field.

\begin{proposition}[$cu$-disk on hyperbolic and reverse dominated
  times]
  \label{pr:coherentcudisk}
  With the constants and notation of Theorem~\ref{thm:hypblock}, given
  $0<\lambda<\sigma<1$, there exists $a,\delta_1>0$ such that
  $\delta_1<\min\{\delta_0,\varrho\}$ and, if $n>0$ is
  \emph{simultaneously} a $\sigma$-hyperbolic time for $x\in \supp\mu$
  and a $\lambda$-reverse dominated time for $g^nx$ then, for any
  $cu$-disk $\Sigma$ and $0<r\le\delta_1$, with inner radius larger
  than $r$ around $x$, for each $0 \le k \le n$ and for every
  $y \in \Sigma$ satisfying $d(g^n (x), g^n (y))\le r$, we have
\begin{enumerate}[(i)]
\item
  $d(g^kx, g^ky )
  \le
  \sigma^{(n-k)/2}\cdot d(g^nx, g^ny)
  \le
  \sigma^{(n-k)/2}r$; and
\item $Dg^k(y)\cdot T_y\Sigma \subset
  C^{cu}_{\lambda^{(n-k)/2}\cdot a}(g^ky)$.
\end{enumerate}
\end{proposition}

\begin{proof}
  This follows from~\cite[Lemma 3.7, Proposition 3.8]{CMY2017}; see
  also~\cite[Lemma 2.1]{caomizou} or~\cite[Proposition 4.1]{caomizou2025a}.
\end{proof}

Analogously, we obtain the following version for a disk tangent to
center-stable cone field on points of the stable coherent hyperbolic
block $\cH_s$.

\begin{proposition}[$cs$-disk on reverse hyperbolic and dominated
  times]
  \label{pr:cohcsdisk}
  In the same setting of Proposition~\ref{pr:coherentcudisk}, given
  $0<\lambda<\sigma<1$, there exists $a,\delta_1>0$ such that
  $\delta_1<\min\{\delta_0,\varrho\}$ and, if $n>0$ is
  \emph{simultaneously} a $\lambda$-dominated time for $x\in \supp\mu$
  and a $\sigma$-reverse hyperbolic time for $g^nx$ then, for any
  $cs$-disk $\Sigma$ and $0<r\le\delta_1$, with inner radius larger
  than $r$ around $g^nx$, for each $0 \le k \le n$ and for every
  $y \in\Sigma$ satisfying $d(x, g^{-n}y)\le r$, we have
\begin{enumerate}[(i)]
\item
  $d (g^kx, g^{k-n}y )
  \le
  \sigma^{k/2}\cdot d(x, g^{-n}y)
  \le
  \sigma^{k/2}r$; and
\item $Dg^{k-n}(y)\cdot T_y\Sigma \subset
  C^{cs}_{\lambda^{(n-k)/2}\cdot a}(g^{k-n}y)$.
\end{enumerate}
\end{proposition}

\begin{proof}
  We exchange $g$ by $g^{-1}$ and exchange $E^{cs}$ and $E^{cu}$, and
  apply the same proof of Proposition~\ref{pr:coherentcudisk}.
\end{proof}

\begin{remark}[dependence of $\delta_1$ and $\alpha$]
  \label{rmk:radepend}
  The values of $\delta_1,\alpha>0$ in the above results depend on
  $\delta_0,\varrho$ and the modulus of (uniform) continuity of the
  continuous extension $TU=E^{cs}\oplus E^{cu}$ of the hyperbolic
  Oseledets' splitting $E^s\oplus E^u$ of $\mu$, as well on the values
  of $0<\lambda<1<\sigma$. Moreover, $\delta_0$ depends also on the
  parameter $N$. Hence, $\delta_1=\delta_1(f,\chi(\mu),N)$ is a
  function of $f$, $N$ and $\mu$ through $\chi(\mu)$.
\end{remark}

\subsection{Obtaining local (un)stable invariant disks}
\label{sec:obtain-unstable-loca}

We show that we can iterate the construction of $cs$-disks and
$cu$-disks following Propositions~\ref{pr:coherentcudisk}
and~\ref{pr:cohcsdisk} to obtain a converging sequence of disks in the
$C^1$-topology.

Let $Z\subset\supp\mu$ be a full $\mu$-measure subset for which the
statements of Proposition~\ref{pr:NUEfrompos} hold true for all
$x\in Z$, and also so that such $x$ is recurrent, i.e., we can find integer
sequences $n_k,m_k\to+\infty$ so that $g^{n_k}x\to x$ and
$g^{-m_k}x\to x$.

\subsubsection{Stable disks of uniform size}
\label{sec:stable-leaves-unifor}

For each $x\in Z\cap B^s$ (where $B^s$ is given by
Theorem~\ref{thm:blockpositive}), we have
\begin{itemize}
\item a reverse $\sigma_s$-hyperbolic time for $g^ix$, for each
  $i\ge1$; and 
\item there exists a sequence $n_1<n_2<\dots$ of positive integers so
  that each $n_i$ is a $\sigma_u\sigma_s$-dominated time for $x$;
\end{itemize}
where $g:=f^N$ for a fixed $N\ge1$ (also given by
Theorem~\ref{thm:blockpositive}).

For each $i>1$, choosing a $cs$-disk
$\Delta_i=\exp_{g^{n_i}x}\big(E^{cs}_{g^{n_i}x}\cap
B(0,\delta_1)\big)\subset U$ at $g^{n_i}x$ we get, from
Proposition~\ref{pr:cohcsdisk}, a neighborhood $V_i$ of $g^{n_i}x$
in $\Delta_i$ so that for each $k=1,\dots,n_i$
\begin{enumerate}[(a)]
\item $g^{-k}V_i$ is a $cs$-disk through $g^{n_i-k}x$ with radius
  at most $\delta_1$; and
\item $g^k:g^{-k}V_i\to V_i$ is a
  $(C\sigma_s^{k/2})$-contraction; and also
\item for each $y\in V_i$ the tangent space
  $T_{g^{-k}y}g^{-k}V_i$ converges to $E^{cs}_{g^{-k}y}$, i.e.
  $T_{g^{-k}y}g^{-k}V_i\subset C^s_{c(\sigma_s\sigma_u)^i\cdot
    a}(g^{-k}y)$.
\end{enumerate}
If we set $D_i:=g^{-n_i}V_i$ for $i\ge1$, then $(D_i)_{i\ge1}$ is
\emph{uniformly equicontinuous in the $C^1$ topology}. Indeed,
writing $D_i=\exp_x\graph(\gamma^{cs}_i)$ for the $C^1$
map $\gamma^{cs}_i:E^{cs}_x(\delta)\to E^{cu}_x$ with
$\gamma^{cs}_i(0)=0$, we have that $(\gamma^{cs}_i)_{i\ge1}$ is an
equibounded and equicontinuous family of functions, with values on an
Euclidean space and relatively compact domains in another Euclidean
space. Thus, we can find a uniformly convergent subsequence
$\gamma^{cs}_{i_k}\to\gamma^{cs}$ as $k\to\infty$ to the continuous
function $\gamma^{cs}:E^{cs}(\delta_1)\to E^{cu}_x$, by the
Ascoli-Arzela Theorem. We set $D:=\exp_x\graph(\gamma^{cs})$.

To simplify the notation, we now work on $T_xM$ and identify
$E^*_y$ and $C^*_a(y)$, $*\in\{cs,cu\}$ with the corresponding
objects transported by
$D(\exp_x)^{-1}$ from $\exp_x(T_xM\cap B(0,\delta_1))$ to
$T_xM\simeq\RR^d$.

Fixing $\epsilon>0$, from condition (c) above, we can find $k_0>0$ so
that for $k\ge k_0$ and $y\in D_{i_k}$ we have
$T_yD_{i_k}\subset C^{cs}_\epsilon(y)$.  By continuity of
$\gamma^{cs}$ and of the splitting $E^{cs}\oplus E^{cu}$, analogously
to~\eqref{eq:localgraph}, we can find $\delta>0$ so that for
$y=(u,\gamma^{cs}(u))$ and $z=(v,\gamma^{cs}(v))$ we obtain
\begin{align}\label{eq:conecs0}
  d(u,v)<\delta, u,v\in E^{cs}_x(\delta_1)
  \implies
  E^{cs}_z\subset
  C^{cs}_\epsilon(y)
  \,\&\,
    C^{cs}_\epsilon(z)
  \subset
  C^{cs}_{2\epsilon}(y).
\end{align}
Hence, for $y_k=(u,\gamma_{i_k}^{cs}(u))$ and
$z_k=(v,\gamma_{i_k}^{cs}(v))$ with $k\ge k_1>k_0$ so that
$\|\gamma^{cs}_{i_k}-\gamma^{cs}\|_0<\delta$, we get
\begin{align}\label{eq:taneigh}
  E^{cs}_{z_k}
  \subset
  C^{cs}_\epsilon(z)
  \subset
  C^{cs}_{2\epsilon}(y).
\end{align}
In this representation, the inclusion~\eqref{eq:taneigh} means that
$\|D\gamma^{cs}_{i_k}(u)-D\gamma^{cs}_{i_k}(v)\|\le2\epsilon$ for
$k\ge k_1$ for all $u,v\in E^{cs}_x(\delta)$ such that
$d(u,v)<\delta$.

Thus, since $\epsilon>0$ was arbitrary, $(D\gamma^{cs}_{i_k})_k$ is a
equibounded and equicontinuous sequence of maps or, equivalently, the
entries of the canonical matrix representation of
$v\in E^{cs}_y(\delta)\mapsto D\gamma^{cs}_{i_k}(v)\in
\cL(E^{cs}_y,E^{cu}_y)$ form a finite collection of equicontinuous and
equibounded sequences of real functions, where $\cL(E^{cs}_y,E^{cu}_y)$
is the space of linear maps $E^{cs}_y\to E^{cu}_y$.

Hence, for some subsequence of $(i_k)_{k\ge1}$, which we keep writing
$i_k$ to simplify the notation, there exists the uniform limit given
by a continuous map $A:E^{cs}_y(\delta)\to \cL(E^{cs}_y,E^{cu}_y)$,
and $\sup_{\|v\|\le \delta}|D\gamma^{cs}_{i_k}(v)-A(v)|\to 0$ when
$k\to\infty$.

Moreover, since $\gamma^{cs}_i$ is continuously differentiable for
each $i$, for any $v\in E^{cs}_y(\delta)$ we can write
$ \gamma^{cs}_{i_k}(v) = \gamma^{cs}_{i_k}(0)+
\int_0^1D\gamma^{cs}_{i_k}(tv)\cdot v\,dt$.
Letting $k\to\infty$ we
obtain $\gamma^{cs}(v)=\gamma^{cs}(0)+ \int_0^1 A(tv)\cdot v\,dt$ and,
since $v\in E^{cs}_y(\delta)$ was arbitrarily fixed, then
$\gamma^{cs}$ is continuously differentiable and $A=D\gamma^{cs}$.

We have shown that $D_{i_k}$ converges in the $C^1$ topology to the
$cs$-disk $D$. From property (c) we additionally have that
$T_y D=E^{cs}_y$ for all $y\in D$.

Finally, property (b) ensures that, for each fixed $n\ge1$ we have
that $g^n\mid D_{i_k}$ is a $C\sigma_s^{n/2}$-contraction.  Thus,
$g^n\mid D$ is also a $C\sigma_s^{n/2}$-contraction by uniform
convergence.  We conclude that $D=W^s_x(\delta_1)$ \emph{is a stable
  disk of $x$ with respect to $g$}.

\subsubsection{Unstable disks of uniform size}
\label{sec:unstable-leaves-unifor}

For each $x\in Z\cap B^u$, given by Theorem~\ref{thm:blockpositive},
we analogously obtain, by the previous arguments exchanging $cs$-disk
by $cu$-disk and $g$ by $g^{-1}$ following
Proposition~\ref{pr:coherentcudisk}, \emph{an unstable disk
  $W^u_x(\delta_1)$ with respect to the dynamics of $g$}, tangent to
$E^{cu}$, of inner radius $\delta_1>0$ and backward contraction rate
$C\sigma_u^{1/2}$.

\subsection{Local (un)stable manifolds on the coherent hyperbolic
  blocks $\cH_s$ and $\cH_u$}
\label{sec:unstable-manifolds-c}

We claim that $W^*_x(\delta_1)$ obtained above are \emph{the local
  (un)stable manifolds for} $x\in Z\cap\cH_*, *\in\{s,u\}$.

\begin{proposition}[invariant manifolds on hyperbolic blocks]
  \label{pr:invmanhypblk}
  Fixing $x\in Z\cap\cH_u$, given $y$ such that
  $d(g^{-i}y,g^{-i}x)\to0$ when $i\to+\infty$, then there exists
  $\ell>0$ so that $g^{-\ell} y\in W^u_x(\delta_1)$.

  Analogously, for $y$ such that $d(g^iy,g^ix)\to0$ when $i\to+\infty$
  for a fixed $x\in Z\cap \cH_s$, then there exists $\ell>0$ so that
  $ g^\ell y\in W^s_x(\delta_1)$.
\end{proposition}

This means that $W^*_x(\delta_1)$ is the local $*$-manifold of
$x$ with respect to $g$ for $*\in\{s,u\}$.

\begin{proof}
  For $x\in Z\cap\cH_u$ we have $g^{-\ell_1}x\in B^r$ and so, for
  every small enough $a>0$, we can find small enough $b,\delta>0$ such
  that $Df^{-\ell_1}C^{cs}_b(z)\subset C^{cs}_a(g^{-\ell_1}z)$ for all
  $z\in B(x,\delta)$, and so we also get
  $d(g^{-\ell_1}z,g^{-\ell_1}x)<C\sigma_u^{\ell_1/2}\delta_1$ for
  $z\in W^u_x(\delta_1)$. We recall that $W^u_x(\delta_1)$ is the
  image of the graph of $\gamma^{cu}_x:E^{cu}_x(\delta_1)\to E^{cs}$.

We assume that $C\sigma_u^{\ell_1/2}\delta_1<\delta<\delta_0/2$, where
$\delta_0>0$ is given by Lemma~\ref{le:dynball}. We also assume that
$a>0$ and $0<\delta_0<\wt{\delta}_1=\delta_1(\lambda,\sigma)$ are
small enough satisfying both Propositions~\ref{pr:coherentcudisk}
and~\ref{pr:cohcsdisk} with rates $\sigma=\sigma_*^{3/4}$ and
$\lambda=(\sigma_u\sigma_s)^{3/4}$, $*\in\{s,u\}$.

Since $x$ is recurrent we can assume, without loss of generality,
that $d(g^{-n}x,g^{-n}y)<\delta<\delta_0/2$ for all $n\ge0$. In
particular, we can write $y=\exp_x(u_0,v_0)$, with
$u_0\in E^{cu}(\delta_0/2)$ and $v_0\in E^{cs}(\delta_0/2)$ in local
coordinates.

\begin{figure}[htpb]
  \centering
  \includegraphics[width=10cm]{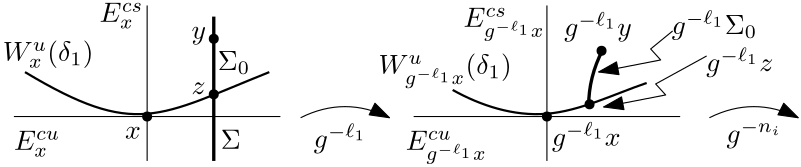}
  \caption{The $cu$-disk from $y$ to $z$ on $W^{u}_x(\delta_1)$ and
    its iterate under $g^{-\ell_1}$.} 
  \label{fig:uniq}
\end{figure}

Hence, we can find a $cs$-disk $\Sigma=(u_0,v_0)+E^{cs}_x$ containing
a minimal closed ball $\Sigma_0$ around $y$ so that
$\Sigma_0\cap W^u_x(\delta_1)$ is a unique point $z$. We note that
$\exp_x\Sigma$ is a disk tangent to $C^{cs}_b(w)$, for all
$w\in\Sigma$ by construction; see Figure~\ref{fig:uniq}.

Therefore, $g^{-\ell_1}\Sigma_0$ is a $cs$-disk tangent to $C^{cs}_a$
in the $\delta$-neighborhood of $g^{-\ell_1}x\in B^r$,
\emph{intersecting $g^{-\ell_1}W^u_x(\delta_1)$ only on $g^{-n}z$}, by
invariance of the unstable disks.

Moreover, since
$d(g^{-\ell_1-n}z,g^{-\ell_1-n}x)\le
C\sigma_u^{-(\ell_1+n)/2}\delta<\delta_0/2$ for all $n>0$ and likewise
for the backward orbit of $y$, then, in particular,
$d(g^{-\ell_1-n}z,g^{-\ell_1-n}y)<\delta_0$. In addition, we can
borrow the domination from $g^{-\ell_1-n}x$ to $g^{-\ell_1-n}y$ using
Lemma~\ref{le:dynball}, which provides
\begin{align*}
  \prod\nolimits_{i=1}^{k}
  \frac{\|Dg\mid E^s_{g^{-i}g^{-\ell_1}y}\|}{\|(Dg\mid
  E^u_{g^{-i}g^{-\ell_1} y})^{-1}\|^{-1}} \le c(\sigma_u\sigma_s)^{3k/4},
  \quad k\ge1.
\end{align*}
Since
$ \big| S_n^{g^{-1}}\phi^s_N(g^{-\ell_1}x) -
S_n^{g^{-1}}\phi^s_N(g^{-\ell_1}y)\big| \le -n\cdot c_s/4 $ for all
$n>0$ and $x\in Z$, we also obtain
$S_n^{g^{-1}}\phi^s_N(g^{-\ell_1}y)\le -3nc_s/4$ for all large enough
$n>0$. Hence, there are infinitely many $\sigma_s^{3/4}$-reverse
hyperbolic times $n_i>0$ for $g^{-n_i-\ell_1}y$, i.e.,
\begin{align*}
  \prod\nolimits_{i=0}^{k-1}\|Dg\mid E^s_{g^{-n_i+k}g^{-\ell_1}y}\| \le
  \sigma_s^{3k/4}, \quad 0<k\le n_i, \quad n_1<n_2<\ldots.
\end{align*}
Recursively defining
$\Sigma_1:=g^{-\ell_1}\Sigma_0\cap B(g^{-\ell_1}y,\delta_0)$ and
$\Sigma_{n+1}:= B(g^{-\ell_1-n-1}y,\delta_0)\cap g^{-1}\Sigma_n$ for
$n>1$ then, from Proposition~\ref{pr:cohcsdisk}, $\Sigma_{n_i}$
becomes a $cs$-disk with inner radius $\delta_0$ around
$g^{-\ell_1-n_i}y$ and also $g^{-\ell_1-n_i}z\in\Sigma_{n_i}$.

Therefore, we deduce that
$d(g^{-\ell_1}y,g^{-\ell_1}z)\le C\sigma_s^{3n_i/4}\delta_0$ for all
$i\ge1$. Thus $y=z$ and $y\in W^u_x(\delta_1)$. Since we allowed some
backward iterations before applying the above arguments, the statement
of the proposition follows.

Analogous arguments prove uniqueness of the stable disk
$W^s_x(\delta_1)$ for $x\in Z\in\cH_s$.
\end{proof}

\subsection{Local hyperbolic manifolds on the coherent block $\cH_{su}$}
\label{sec:hyperb-unstable-mani}

From the proof of Theorem~\ref{thm:hypblock}, there exists
$\ell_3\in\ZZ^+$ so that $\cH_{su}:=\cH_u\cap g^{-\ell_3}\cH_s$
satisfies $\mu(\cH_{su})>\theta_d^2\theta_s\theta_u/2>0$. Since the
stable disks just obtained are $g$-invariant by construction, that is,
$g(W^s_x(\delta_1))\subset W^s_{gx}(C\sigma_s^{1/2}\delta_1)$, then we
can find a constant $\kappa=\max\{L_0,L_1\}^N>0$ (recall $L_0,L_1$
from Remark~\ref{rmk:unifbddfreqmass}) such that for
$x\in Z\cap\cH_{su}$
\begin{itemize}
\item there exists a stable disk $W^s_x(\delta_1\kappa^{-\ell_3})$ so that
  $g^{\ell_3}W^s_x(\delta_1\kappa^{-\ell_3})\subset W^s_{g^{\ell_3}
    x}(\delta_1)$; and
\item $d(g^iy,g^ix)\le \kappa^{\ell_3} \sigma_s^{i/2}d(y,x)$ for all
  $i\ge0$ and $y\in W^s_x(\delta_1/\kappa)$.
\end{itemize}
Since we also have that $x\in Z\cap\cH_{su}$, we get
\begin{itemize}
\item $d(g^{-i}y,g^{-i}x)\le C\sigma_u^{i/2}d(y,x)$ for all $i\ge0$
  and  $y\in W^u_x(\delta_1)$.
\end{itemize}

\subsubsection{Continuous extension to the coherent blocks}
\label{sec:contin-extens-closur}

Given a sequence $(x_n)_{n\ge1}$ in $Z\cap \cH_*$ converging to
$x\in Z\cap\cH_*$, the sequence of disks
$W^*=\big(W^*_{x_n}(\delta_1)\big)_{n\ge1}$ admits an accumulation
point $D$ in the $C^1$ topology, which is a graph just as before with
inner radius $\delta_1$. This limit disk $D$ also inherits the
expansion or contraction properties of the sequence $W^*$. Thus, by
uniqueness, it is a stable or unstable disk, respectively, that is,
$D=W^*_x(\delta_1)$ for $*\in\{s,u\}$.

Hence, we obtain a continuous $C^1$ collection
$x\in Z\cap \cH_*\mapsto W^*_x(\delta_1)$ of stable ($*=s$) and unstable
($*=u$) disks. Naturally, by the $C^1$ smoothness of $f$, we also
obtain the continuous $C^1$ family
$x\in \cH_{su}\cap Z\mapsto W^u_x(\delta_1)$ of unstable disk and
$x\in \cH_{su}\cap Z\mapsto W^s_x(\delta_1\kappa^{-\ell_1})$ of stable
disks.

\begin{remark}[Borel measurability]
  \label{rmk:Borel0}
  This shows that $x\in Z\cap\cH_*\mapsto W^*_x(\delta_1)$ is Borel
  measurable for $*\in\{s,u\}$ and well as
  $x\in Z\cap\cH_{su}\mapsto W^s_x(\kappa^{-\ell_1}\delta_1)$.
\end{remark}

Therefore, since in a compact neighborhood $V\subset U$ of $\supp\mu$
the splitting $E^{cs}\oplus E^{cu}$ is uniformly continuous, the same
compactness argument enables us to obtain a continuous extension
$x\in \ov{Z\cap\cH_*}\mapsto W^*_x(\delta_1), *\in\{s,u,su\}$ of the
above collections to the closure of $Z\cap\cH_s$, $Z\cap\cH_u$ and
$Z\cap\cH_{su}$, which are compact subsets.

\subsection{The temperate radius function and rate constant}
\label{sec:temper-radius-functi}

We recall that $\mu$ is $f$-ergodic and, from the proof of
Theorem~\ref{thm:hypblock}, $k\cdot\mu=\nu+\dots+f^k_*\nu$, with $\nu$
a $g$-ergodic and invariant probability measure, where $g=f^N$ and
$k\ge1$ divides $N$. Hence, $\mu$-a.e $x$
admits iterates $f^ix\in Z\cap \cH_u$ and $f^{-j}x\in Z\cap\cH_s$, for
some $i,j\ge0$. We note that $f$ and $g$ commute.

We note that if $f^{-j}x\in Z\cap\cH_s$, then $j=mN+i$ for some
$i\in\{0,\dots,N-1\}$ and $f^j\big(W^s_{f^{-j}x}(\delta_1)\big)$ is a
$cs$-disk with inner radius at most $L_f^i\sigma_s^{m/2}\delta_1$,
where $L_f=\max\{L_0,L_1\}$\footnote{Recall
  Remark~\ref{rmk:unifbddfreqmass}.} is a Lipschitz constant for $f$
and for $f^{-1}$.

Moreover, if $\delta(x)>0$ is the biggest $r>0$ so that
$f^j\big(W^s_{f^{-j}x}(\delta_1)\big)=\exp_x\graph(\gamma^{cs})$ is the
image of the graph of $\gamma^{cs}:E^{cs}(r)\to E^{cu}$, then
\begin{align*}
  d(y,x)
  &=
    d(f^{j}f^{-j}y,f^{j}f^{-j}x)
    \ge
    L_f^{-j}d(f^{-j}y,f^{-j}x)
\end{align*}
and for $k+j=mN+i$ with $m\ge0$ and $0\le i<N$ we get
\begin{align}
  d(f^ky,f^kx)
  &=\nonumber
    d(f^{k+j}f^{-j}y,f^{k+j}f^{-j}x)
    \le
    L_f^i C \sigma_s^{m/2}d(f^{-j}y,f^{-j}x)
  \\
  &\le \label{eq:ratecont}
    C L_f^{i+j} \sigma_s^{m/2} d(y,x)
  \le
    \left(\frac{C}{\sigma_s^{1/2}}\right)\cdot L_f^{i+j}
    \big(\sigma_s^{1/2N}\big)^{Nm+i} d(y,x)
\end{align}
for $y$ so that $f^{-j}y\in W^s_{f^{-j}x}(\delta_1)$.  Thus, the
radius $\delta(x)$ of the local stable manifold $W^s_x(\delta(x))$
and
the constant $\eta(x)$ on the contracting rate are bounded as 
follows
\begin{align}
  \label{eq:bdddeltaeta}
  L_f^{-j}\delta_1\le\delta(x)\le \delta_1
  \qand
  \eta(x)\le L_f^{N+j}.
\end{align}
We partition $\supp\mu$ into first visit times as follows: let
\begin{align*}
  \tau=\tau_s:\supp\mu\to\ZZ_0^+,
  \quad
  x\mapsto \min\{k\ge0: f^kx\in Z\cap\cH_s\}
\end{align*}
and $\supp\mu=\cup_{k\ge0}\tau^{-1}(\{k\})$ up to a $\mu$-null
subset.

For $x\in Z$ with $\tau(x)=j\in\ZZ^+$ \emph{we define}
$W^s_x(\delta(x)) \subset f^j\big(W^s_{f^{-j}x}(\delta_1)\big)$ with
$\delta(x)$ as above.
We can estimate from the left-hand side of~\eqref{eq:bdddeltaeta}
\begin{align*}
  \int\log\delta^{-1}\,d\mu
  &\le 
  \sum\nolimits_{k\ge0}\left(-\log\delta_1+k\log L_f\right)
  \nu(\tau^{-1}\{k\})
  \\
  &=
    -\log\delta_1
    +
    \log L_f\sum\nolimits_{k\ge1}k\cdot\nu(\tau^{-1}\{k\})
  \\
  &=
    -\log\delta_1+\log L_f\cdot
    \nu\big(\supp(\nu)\setminus\cH_s\big),
\end{align*}
because $(\supp\mu,f,\mu)$ is an ergodic automorphism. Similarly,
using the right-hand side of~\eqref{eq:bdddeltaeta}, we
obtain $\int\log\eta\,d\mu<\infty$.  Since $\eta(x)$ and
$\delta(x)$ are bounded by construction, we conclude that
$\log\delta\in L^1(\mu)$ and $\log\eta\in L^1(\mu)$. Therefore we
obtain
\begin{align*}
  \lim_{n\to\pm\infty}\frac1n\log\delta(f^nx)^{-1}
  =
  0
  =
  \lim_{n\to\pm\infty}\frac1n\log\eta(f^nx), 
\end{align*}
for $x$ on a full $\mu$-measure invariant subset $Z$ of $\supp\mu$. We
recall the following.

\begin{lemma}[Tempering kernel]
  \label{le:bddtempered}
  Let $F:M\circlearrowleft$ be measurable and invertible and
  $\kappa:M\to\RR^+$ be a positive measurable function tempered on the
  invariant subset $Z\subset M$, that is,
  $\lim_{n\to\pm\infty}\frac1n\log\kappa(F^nz)=0, z\in Z$. Then, for
  each $\epsilon>0$ there is a measurable function
  $\kappa_\epsilon:Z\to\RR^+$ such that $\kappa\le \kappa_\epsilon$
  for $x\in Z$ and
  $e^{-\epsilon}\kappa_\epsilon(x)\le \kappa_\epsilon(Fx)\le
  \kappa_\epsilon(x) e^{\epsilon}$.
\end{lemma}

\begin{proof}
  See e.g.~\cite[Lemma 3.5.7]{BarPes2007}.
\end{proof}

This ensures that we can bound $\delta^{-1}$ and $\eta$ by
$\delta_\epsilon,\eta_\epsilon:Z\to\RR^+$, for $\epsilon>0$ so that
$e^\epsilon\sigma_*^{1/2}<\sigma_*^{1/100}, *\in\{s,u\}$, that is
$\delta(x)^{-1}\le\delta_\epsilon(x)$ and
$\eta(x)\le\eta_\epsilon(x), z\in Z$.

Analogously, we can apply the same argument for the radius function
and the rate constant of local unstable disks iterated from the
points in $Z\cap\cH_u$.

\begin{remark}[Global Borel measurability]
  \label{rmk:borel1}
  From Remark~\ref{rmk:Borel0} this construction ensures that
  $x\in Z\mapsto W^*_x(\delta(x))$ is a Borel measurable function for
  $*\in\{s,u\}$.
\end{remark}

This completes the proof of items (1), (2a) and (3) of the statement
of Theorem~\ref{mthm:PesinC1} after setting $Y=Z$,
$\delta=\delta_\epsilon$ and $\eta=\eta_\epsilon$.

\subsection{Global invariant manifolds and uniform size on coherent
  blocks}
\label{sec:global-invari-manifo}

As usual, we set the \emph{global stable/unstable manifolds}
\begin{align*}
  W^s_x:=\bigcup\nolimits_{m\ge0}g^{-m}\big(W^s_{g^mx}(\delta(g^mx))\big)
  \qand
  W^u_x:=\bigcup\nolimits_{m\ge0}g^{m}\big(W^u_{g^{-m}x}(\delta(g^{-m}x))\big)
\end{align*}
and these coincide with $W^s_x(g):=\{y\in M: d(g^mx,g^my)\to0$ when
$m\to+\infty\}$ and $W^u_x(g):=\{y\in M: d(g^{-m}x,g^{-m}y)\to0$ when
$m\to+\infty\}$, respectively, for $x\in Z\cap\cH_{su}$, from
Proposition~\ref{pr:invmanhypblk} and
Subsection~\ref{sec:hyperb-unstable-mani}.

We have $W^*_x(\delta_1)\subset W^*_x(g)$ for $x\in Z\cap\cH_{su}$ and
$*\in\{s,u\}$, since $y\in W^s_x(\delta_1)$ satisfies
$d(g^iy,g^ix)\le C\sigma_s^{i/2}\delta_1\to0$ when $i\to+\infty$ and
similarly for $x\in W^u_x(\delta_1)$. Hence, we can say that
$\delta(x)\ge \delta_1$ and $\eta(x)\le C$ for
$x\in \ov{Z\cap\cH_{su}}$.

\subsection{Back to the dynamics of the original diffeomorphism}
\label{sec:back-dynamics-origin}

It is easy to use $g=f^N$ to go back to the dynamics of the original
diffeomorphism $f$, since $g$ and $f^{\pm1}$ commute. We write
$W^s_x(f):=\{y\in M: d(f^mx,f^my)\to0$ when $m\to+\infty\}$, then
$W^s_x(f)\subset W^s_x(g)$ by definition.

Reciprocally, for $k>0$ we have $k=mN+i$ with $i\in\{0,\dots,N-1\}$
and $m=m(k)\to+\infty$ when $k\to+\infty$, then $f^lx=f^ig^mx$ and so
\begin{align*}
  d\big( f^ig^my,f^ig^mx\big)
  \le
  \kappa \cdot d(g^my,g^mx)\to0
  \quad\text{when}\quad
  k\to+\infty
\end{align*}
whenever $y\in W^s_x(g)$, where $\kappa>0$ is a Lipschitz constant for
$f^i, i=1,\dots,N-1$. Thus we conclude $W^s_x(g)= W^s_x(f)$.

For the invariance, $y\in f(W^s_x(f))$ is such that we can find
$\bar y\in W^s_x(f)$ so that $y=f\bar y$ satisfies
\begin{align*}
  d(g^my,g^m fx)=d(g^mf\bar y , g^m fy ) = d(f g^m\bar y, f g^m x)\to
  0, \quad m\to+\infty,
\end{align*}
since $f$ is continuous. Thus, $f(W^s_x(f))\subset W^s_{fx}(f)$.
Reciprocally, if $y\in W^s_{fx}(f)$ we have $d(g^my,g^m fx)\to0$ when
$m\to+\infty$, then also $d(f^{-1} g^m y , f^{-1} g^m f x)\to0$ since
$f^{-1}$ is continuous. Therefore, we arrive at
\begin{align*}
  d(f^{-1} g^m y , f^{-1} g^m f x)
  =
  d(  g^m f^{-1} y ,  g^m x)\to 0, \quad m\to+\infty,
\end{align*}
which shows that $f^{-1} W^s_{fx}(f)\subset W^s_x(f)$, or
$W^s_{fx}(f)\subset f(W^s_x(f))$, since $f$ is invertible. We conclude
that $f(W^s_x(f))=W^s_{fx}(f)$.

Similarly, with the obvious definitions, we obtain $W^u_x(f)=W^u_x(g)$
and $f(W^u_x(f))=W^u_{fx}(f)$ for $x\in Z$.

For the rates of contraction, given $y,y'\in W^s_x(\delta(x))$ for some
$x\in Z$ and $k\ge1$ we get from~\eqref{eq:ratecont} and the choice of
tempering kernel
\begin{align*}
  d( f^k y, f^ky')
  &\le
    C_1 \eta_\epsilon(x) \big(\sigma_s^{1/2N}\big)^n \cdot
    d(y,y'),
\end{align*}
where $C_1:=C\sigma_s^{-1/2}$.
Analogously, we get $d(f^{-n}y,f^{-n}y')\le C_2
\eta_\epsilon(x)\big(\sigma_u^{1/2N})^{-n} \cdot d(y,y')$ for $y,y'\in
W^u_x(\delta(x))$ and $n\ge1$, where $C_2:=C\sigma_u^{-1/2}$.

\begin{remark}[rates of contraction/expansion]
  \label{rmk:rates-c-e}
  It is routine to check that we have obtained the following
  expansion/contraction rates
  \begin{align*}
    \sigma
    &:=\sigma_u^{-1/2N}
    =
      \big(e^{\lambda_u-\epsilon}\big)^{7/16}>1
      \qand
    \lambda
    :=
      \sigma_s^{1/2N}
      =
      \big(e^{\lambda_s+\epsilon}\big)^{7/16}<1;
  \end{align*}
  as functions of the exponents $\lambda_s,\lambda_u$ and the constant
  $\epsilon$ which depends on the choice of the iterate $N$. We
  clearly also have $\lambda e^\epsilon<1<\sigma e^{-\epsilon}$.
\end{remark}

This completes the proof of items (2b)-(2c) and (4) of the statement
of Theorem~\ref{mthm:PesinC1}, after setting $\varrho_1=\delta_1$ and
$\eta_0=C$ and also $\cH=\ov{Z\cap\cH_{su}}$.

\subsection{Coherent hyperbolic block is a Pesin's Hyperbolic Block}
\label{sec:coherent-hyperb-bloc}

By hyperbolicity and ergodicity of $\mu$, the
following is well-defined for $\mu$-a.e. $x$
\begin{align*}
  \langle u,v\rangle_s
  &:=
  \sum\nolimits_{n\ge0}\langle Df^n(x)u,Df^n(x)v\rangle
    e^{n\chi/2}, \quad u,v\in E^s_x \qand
  \\
  \langle u,v\rangle_u
  &:=
  \sum\nolimits_{n\ge0}\langle Df^{-n}(x)u,Df^{-n}(x)v\rangle
    e^{n\chi/2}, \quad u,v\in E^u_x;
\end{align*}
where $\chi:=\chi(\mu)>0$ and $\langle \cdot,\cdot\rangle=\|\cdot\|^2$
is the Riemannian inner product inducing the Riemannian norm.

These are analogous to the Lyapunov's inner
product~\cite[Thm. 5.6.1]{BarPes2007} and likewise depend measurably
on the tangent spaces of $\mu$-a.e. $x$. The corresponding norms
$|\cdot|_*=\langle \cdot,\cdot\rangle_*$ vary continuously within the
coherent blocks $B^*, *\in\{s,u\}$, and it is straightforward to check
that
$|Df\mid E^s_x|_s \le e^{-\chi/2} \qand |Df^{-1}\mid E^u_x|_u \le
e^{-\chi/2}|v^u|_u$, for $\mu$-a.e. $x$.

It is standard that there exist
linear isomorphisms $Q_s(x):E^s_x\circlearrowleft$ and
$Q_u(x):E^u_x\circlearrowleft$ so that
  \begin{align*}
    |Q_s(x) u|_s=\|u\|, \quad u\in E^s_x
    \quad\&\quad
    |Q_u(x) w|_u=\|w\|, \quad  w\in E^u_x
  \end{align*}
  which are only uniquely specified by the above property on
  one-dimensional subspaces. By the measurability of the splitting
  $E^s_x\oplus E^u_x$ with respect to $x$, we can find a measurable
  family $Q_*(x), *\in\{s,u\}$. Thus, we can define a norm on $T_x M$
  as follows: for $w\in T_xM$,
  $w=w^s+w^u, w^s\in E^s_x, w^u\in E^u_x$, we set
  $|w|^2:=|w^s|_s^2+|w^u|_u^2$ and automatically have
  $\|w\|^2\le 2|w|^2$. Moreover, if $Q(x):=\diag\{Q_s(x),Q_u(x)\}$,
  then $|Q(x)w|=\|w\|\ge\frac1{\sqrt2}\|Q(x)w\|$. For $x\in\cH$ we
  have $\|Q(x)^{-1}\|\le C$ for some constant $C>0$ by the uniform
  rates of expansion/contraction.

  It is standard that $\|Q(x)^{-1}\|$ is tempered:
  $\lim_{n\to+\infty}\frac1n\log\|Q(f^nx)^{-1}\|=0$ for $x\in Z$,
  since $A(x):=Q(fx)^{-1}Df(x)Q(x)$ is a linear cocycle over $f$ with
  the same Lyapunov exponents as $Df$; see e.g.~\cite[Sections 3.5.1
  \& 3.5.2]{BarPes2007}. In fact, by construction we get
  $\max\{\|A\mid E^s_x\|,\|(A\mid E^u_x)^{-1}\|\}\le e^{-\chi/2}, x\in
  Z$. Moreover, given $\epsilon>0$ we can compare $Df^m$ and
  $A^m(x):=A(f^{m-1}x)\circ\cdots\circ A(x)$ for $m\ge0$ and $x\in Z$
  as
  \begin{align*}
    \|Df^m\mid E^s_{f^nx}\|
    &=
      \|Q(f^{m+n}x)A^m(f^nx)Q(f^nx)^{-1}\mid E^s_{f^nx}\|
    \\
    &\le
      \|Q(f^{m+n}x)\|\cdot
      \|A^m(f^nx)Q_s(f^nx)^{-1}\mid E^s_{f^nx}\|
    \\
    &\le
      \sqrt2 \cdot e^{-m\chi/2}\|Q_s(f^nx)^{-1}\mid E^s_{f^nx}\|
      \le
      \sqrt2\cdot \omega_\epsilon(x) e^{\epsilon|n|-m\chi/2},
  \end{align*}
  where $n\in\ZZ$ and $\omega_\epsilon(x)\ge\|Q(x)^{-1}\|$ by the
  Tempering Kernel Lemma~\ref{le:bddtempered}.

  This provides the left-hand side of~\eqref{eq:Pesinblock}, since we
  can replace $\omega_\epsilon(x)$ by $C$ for $x\in Z\cap\cH$.  Similarly,
  we obtain the right-hand side.

  This shows that $\cH$ \emph{is also a Hyperbolic Block of Pesin with
    specific parameters} $\chi,\epsilon,C$.  Moreover, since $\cH$ is
  defined independently of the adapted norms $|\cdot|_*, *\in\{s,u\}$,
  then the value of $\epsilon>0$ can be fixed arbitrarily small
  uniformly on $x\in Z\cap\cH$.
  
  \begin{remark}[growing compact sequence of hyperbolic blocks]
    \label{rmk:hypblocks}
    The increasing sequence of compact subsets
    $\cH_n:=\cup_{i=-n}^n f^i\big( \ov{ Z\cap\cH_{su} } \big)$ has the
    same properties of Pesin's \emph{Hyperbolic Blocks}: continuous
    hyperbolic splitting with the same rates of expansion/contraction
    but with constants with at most subexponential growth, such that
    $\mu(\cH_n)\to1$ when $n\to+\infty$. In our
    setting the angle of the splitting is bounded below away from zero
    by continuity of the splitting.
  \end{remark}


\section{Proof of the corollaries}
\label{sec:proof-corollaries}

Here we prove Corollaries~\ref{mcor:PRec} and~\ref{mcor:hWus} showing
how its statements follow from Theorem~\ref{mthm:PesinC1} and its
proof.

\begin{proof}[Proof of Corollary~\ref{mcor:PRec}]
  We take $f\in\diff^1(M)$, 
  $\chi_0>0$ and $N_0\in\ZZ^+$. Then,
  from Theorem~\ref{mthm:PesinC1} and its proof,
  we can find
  \begin{itemize}
  \item $\theta=\theta(f,\chi_0)>0$ from
    Remark~\ref{rmk:unifbddfreqmass} and expressions~\eqref{eq:thetau}
    and~\eqref{eq:thetasd}; and
  \item $\delta_1=\delta_1(f,\chi_0,N_0)>0$  from
    Remark~\ref{rmk:radepend}
  \end{itemize}
  such that for $\mu\in\hyp(f,\chi_0,N_0)$, we obtain
  $\mu\big( \cH(f,\chi_0,\vrho_1)\big) >\theta(f,\chi_0)$.

  We finish the proof by setting $\theta_0=\theta$ and
  $\vrho_0=\delta_1$.
\end{proof}

\begin{proof}[Proof of Corollary~\ref{mcor:hWus}]
  Given a surface diffeomorphism $f\in\diff^1(M^2)$ with positive
  topological entropy $\htop(f\mid_\Lambda)>0$ on the compact
  $f$-invariant set $\Lambda$, then the Variational Principle ensures
  that for any given $\epsilon>0$ we can find an $f$-invariant
  probability measure $\mu$, supported on $\Lambda$, so that
  $h_{\mu}(f)\ge \htop(f\mid_\Lambda)-\epsilon>0$.

  From Ergodic Decomposition and Jacobs' Theorem, we can assume
  without loss of generality that $\mu$ is $f$-ergodic.  Then
  $\lambda_u:=\lim_{n\to+\infty}\frac1n\log\|Df^n(x)\|, \mu$-a.e. $x$
  satisfies $h_\mu(f)\le\lambda_u$ from Ruelle's Inequality.  The
  invertibility of $f$ ensures
  $-\lambda_s:=\lim_{n\to+\infty}\frac1n\log \|Df^n(x)^{-1}\|,
  \mu$-a.e.  $x$ satisfies $h_\mu(f)\le -\lambda_s$ by the same
  inequality. Hence, $\chi(\mu)\ge h_\mu(f) >0$ and
  $\mu\in\hyp(f)$. This shows that every ergodic $f$-invariant
  probability measure $\mu$ supported in $\Lambda$, with $h_\mu(f)>0$
  is hyperbolic and non-atomic.

  Moreover, the Lyapunov subspaces $E^u_x$ and $E^s_x$ are
  one-dimensional for $\mu$-a.e. $x$. Thus
  \begin{align*}
    \lambda_u
    &=
      \lim_{n\to+\infty}\frac1n\log\|Df^n\mid E^u_x\|
      =
      \lim_{n\to+\infty}\frac1n\sum\nolimits_{i=0}^{n-1}\log\|Df\mid E^u_{f^ix}\|
    \\
    &=
      \lim_{n\to+\infty}\frac1n\sum\nolimits_{i=0}^{n-1}\log\|(Df\mid
      E^u_{f^ix})^{-1}\|^{-1};
      \qand
    \\
    \lambda_s
    &=
      \lim_{n\to+\infty}\frac1n\log\|Df^n\mid E^s_x\|
      =
      \lim_{n\to+\infty}\frac1n\sum\nolimits_{i=0}^{n-1}\log\|Df\mid E^u_{f^ix}\|;
  \end{align*}
  and so $N=N(f,\mu)=1$ in this setting.

  In addition, since the Oseledets splitting $E^s_x\oplus E^u_x$ is
  unique for $\mu$-a.e. $x$, because $\dim E^s_x=1=\dim E^u_x$ and
  $\dim M^2=2$, then either $E^s_x=E^{cs}_x$ and $E^u_x=E^{cu}_x$, or
  $E^s_x=E^{cu}_x$ and $E^u_x=E^{cs}_x$; and we obtain a continuous
  extension to a neighborhood of $\Lambda$.

  From Theorem~\ref{mthm:PesinC1} and its proof, namely the
  expressions~\eqref{eq:thetau} and~\eqref{eq:thetasd} and
  Remark~\ref{rmk:unifbddfreqmass}, together with
  Remark~\ref{rmk:radepend}, we find
  $\bar\theta=\theta\big(f,\htop(f\mid_\Lambda)\big)>0$ and 
  $\bar \vrho=\delta_1\big(f,\htop(f\mid_\Lambda),1\big)>0$, since
  $\htop(f\mid_\Lambda)$ is the largest possible value of $\chi(\mu)$
  for all non-atomic hyperbolic $f$-invariant measures supported in
  $\Lambda$.

  Using the same arguments as in the proof of
  Corollary~\ref{mcor:PRec} (simplified since $N=1$ in the present
  setting), the statement of Corollary~\ref{mcor:hWus} follows.

  Indeed, since $\cL(f,\vrho)\subset\cH(f,h,\vrho)$ for any
  $0<h\le\htop(f\mid_\Lambda)$ and $0<\vrho\le\delta_1(f,h,1)$, we have
  shown that: for each $0<h\le\htop(f\mid_\Lambda)$, we have
  $\mu(\cL(f,\vrho))>\theta$ whenever $\mu$ is an ergodic
  $f$-invariant probability measure with $h_{\mu}(f)\ge h$ and
  supported in $\Lambda$.

  This completes the proof of Corollary~\ref{mcor:hWus}.
\end{proof}


\def\cprime{$'$}

\bibliographystyle{abbrv}
\bibliography{../bibliobase/bibliography}

\begin{thebibliography}{10}

\bibitem{Abdenur2011}
F.~Abdenur, C.~Bonatti, and S.~Crovisier.
\newblock Nonuniform hyperbolicity for {$C^1$}-generic diffeomorphisms.
\newblock {\em Israel Journal of Mathematics}, 183(1):1--60, 2011.

\bibitem{ABV00}
J.~F. Alves, C.~Bonatti, and M.~Viana.
\newblock {SRB measures for partially hyperbolic systems whose central
  direction is mostly expanding}.
\newblock {\em {Invent. Math.}}, {140}({2}):{351--398}, {2000}.

\bibitem{Ara2020}
V.~{Araujo}.
\newblock Sinks and sources for {C}$^1$ dynamics whose {L}yapunov exponents
  have constant sign.
\newblock {\em Kyoto Journal of Mathematics}, 57(4):751--788, 2020.

\bibitem{AraPi25}
V.~Araujo and V.~Pinheiro.
\newblock Multidimensional non-uniform hyperbolicity, robust exponential mixing
  and the basin problem.
\newblock {\em Preprint ar{X}iv}, 2504.10264:39, 2025.

\bibitem{AraPi27}
V.~Araujo and V.~Pinheiro.
\newblock Long (un)stable manifolds with positive mass for hyperbolic measures
  of {H}\"older-{$C^1$} diffeomorphisms.
\newblock {\em In preparation}, 2027.

\bibitem{BarPes2007}
L.~Barreira and Y.~Pesin.
\newblock {\em Nonuniform hyperbolicity}, volume 115 of {\em Encyclopedia of
  Mathematics and its Applications}.
\newblock Cambridge University Press, Cambridge, 2007.
\newblock Dynamics of systems with nonzero Lyapunov exponents.

\bibitem{BDV2004}
C.~Bonatti, L.~J. D{\'i}az, and M.~Viana.
\newblock {\em {Dynamics beyond uniform hyperbolicity}}, volume {102} of {\em
  {Encyclopaedia of Mathematical Sciences}}.
\newblock {Springer-Verlag}, {Berlin}, {2005}.
\newblock {A global geometric and probabilistic perspective, Mathematical
  Physics, III}.

\bibitem{BoV00}
C.~Bonatti and M.~Viana.
\newblock {SRB} measures for partially hyperbolic systems whose central
  direction is mostly contracting.
\newblock {\em Israel Journal of Mathematics}, 115(1):157–193, Dec. 2000.

\bibitem{BuCroLi25}
J.~Buzzi, S.~Crovisier, and Y.~Lima.
\newblock Symbolic dynamics for large non-uniformly hyperbolic sets of three
  dimensional flows.
\newblock {\em Advances in Mathematics}, 479:110410, 2025.

\bibitem{buzcrosar25}
J.~Buzzi, S.~Crovisier, and O.~Sarig.
\newblock Strong positive recurrence and exponential mixing for
  diffeomorphisms.
\newblock {\em Preprint ar{X}iv}, 2501.07455, 2025.

\bibitem{caomizou}
Y.~Cao, Z.~Mi, and R.~Zou.
\newblock {$C^1$} {P}esin (un)stable manifolds without domination.
\newblock {\em International Mathematics Research Notices}, 2025(19), Sept.
  2025.

\bibitem{caomizou2025a}
Y.~Cao, Z.~Mi, and R.~Zou.
\newblock Stable manifolds, {H}orseshoes and {L}yapunov exponents for {$C^1$}
  diffeomorphisms without domination.
\newblock {\em Preprint arXiv}, 2512.01269:1--49, 2025.

\bibitem{DolgPes_2002}
D.~Dolgopyat and Y.~Pesin.
\newblock Every compact manifold carries a completely hyperbolic
  diffeomorphism.
\newblock {\em Ergodic Theory and Dynamical Systems}, 22(2):409–435, 2002.

\bibitem{ghezal25}
M.~Ghezal.
\newblock Finiteness of measured homoclinic classes with large {L}yapunov
  exponents for $\mathcal{C}^2$ surface diffeomorphisms.
\newblock {\em Preprint ar{X}iv}, 2504.19908, 2025.

\bibitem{katok80}
A.~Katok.
\newblock {Lyapunov exponents, entropy and periodic orbits for
  diffeomorphisms}.
\newblock {\em {Inst. Hautes {\'E}tudes Sci. Publ. Math.}}, {51}:{137--173},
  {1980}.

\bibitem{LIMA_2020surv}
Y.~Lima.
\newblock Symbolic dynamics for non-uniformly hyperbolic systems.
\newblock {\em Ergodic Theory and Dynamical Systems}, 41(9):2591–2658, 2020.

\bibitem{LimaMatheus2018}
Y.~Lima and C.~Matheus.
\newblock Symbolic dynamics for non-uniformly hyperbolic surface maps with
  discontinuities.
\newblock {\em Annales scientifiques de l'{\'E}cole Normale Sup{\'e}rieure},
  51(1):1--38, 2018.

\bibitem{LuoYang24}
C.~Luo and D.~Yang.
\newblock Ergodic measures with large entropy have long unstable manifolds for
  {$C^\infty$} surface diffeomorphisms.
\newblock {\em Preprint arXiv.org}, 2410.07979, 2024.

\bibitem{LuzzSalas13}
S.~Luzzatto and F.~J. S\'anchez-Salas.
\newblock Uniform hyperbolic approximations of measures with non-zero lyapunov
  exponents.
\newblock {\em Proc. Amer. Math. Soc.}, 141(9):3157--3169, 2013.

\bibitem{Man78}
R.~Ma{\~n}{\'e}.
\newblock {Contributions to the stability conjecture}.
\newblock {\em {Topology}}, {17}:{383--396}, {1978}.

\bibitem{Man87}
R.~Ma{\~n}{\'e}.
\newblock {\em {Ergodic theory and differentiable dynamics}}.
\newblock {Springer Verlag}, {New York}, {1987}.

\bibitem{CMY2017}
Z.~Mi, Y.~Cao, and D.~Yang.
\newblock {SRB} measures for attractors with continuous invariant splittings.
\newblock {\em Mathematische Zeitschrift}, 288(1-2):135--165, Mar. 2018.

\bibitem{Ovadia18}
S.~B. Ovadia.
\newblock Symbolic dynamics for non-uniformly hyperbolic diffeomorphisms of
  compact smooth manifolds.
\newblock {\em Journal of Modern Dynamics}, 13(1):43–113, 2018.

\bibitem{Palis_2005}
J.~Palis.
\newblock A global perspective for non-conservative dynamics.
\newblock {\em Annales de l’Institut Henri Poincaré C, Analyse non
  linéaire}, 22:485–507, Aug. 2005.

\bibitem{Palis_2008}
J.~Palis.
\newblock Open questions leading to a global perspective in dynamics.
\newblock {\em Nonlinearity}, 21(4):T37–T43, Feb. 2008.

\bibitem{Pe76}
Y.~Pesin.
\newblock {Families of invariant manifolds corresponding to non-zero
  characteristic exponents}.
\newblock {\em {Math. USSR. Izv.}}, {10}:{1261--1302}, {1976}.

\bibitem{Pe77}
Y.~B. Pesin.
\newblock {Characteristic {L}yapunov exponents and {S}mooth {E}rgodic
  {T}heory}.
\newblock {\em Russian Mathematical Surveys}, 32(4):55–114, Aug. 1977.

\bibitem{Pinho2011}
V.~Pinheiro.
\newblock Expanding measures.
\newblock {\em Annales de l'Institut Henri Poincar{\'e} C, Analyse non
  lin{\'e}aire}, 28(6):889--939, Dec. 2011.

\bibitem{pinheiro20}
V.~{Pinheiro}.
\newblock {Lift and Synchronization}.
\newblock {\em Preprint ArXiv.org}, 1808.03375, 2020.

\bibitem{Ru78}
D.~Ruelle.
\newblock {An inequality for the entropy of differentiable maps.}
\newblock {\em {Bol. Soc. Bras. Mat.}}, {9}:{83--87}, {1978}.

\bibitem{Sarig2013}
O.~Sarig.
\newblock Symbolic dynamics for surface diffeomorphisms with positive entropy.
\newblock {\em Journal of the American Mathematical Society}, 26(2):341–426,
  2013.

\bibitem{Sh71}
M.~Shub.
\newblock {Lecture Notes in Mathematics}.
\newblock In {\em {Proceedings of the Symposium on Differential Equations and
  Dynamical Systems}}, volume 206, chapter Topologically transitive
  diffeomorphisms on {$T^4$}, page~{39}. {Springer Verlag}, 1971.

\bibitem{tah04}
A.~Tahzibi.
\newblock Stably ergodic diffeomorphisms which are not partially hyperbolic.
\newblock {\em Israel Journal of Mathematics}, 142(1):315–344, Dec. 2004.

\bibitem{ViOl16}
M.~Viana and K.~Oliveira.
\newblock {\em Foundations of ergodic theory}, volume 151 of {\em Cambridge
  Studies in Advanced Mathematics}.
\newblock Cambridge University Press, Cambridge, 2016.

\end{thebibliography}

\end{document}